\pdfoutput=1
\documentclass[reqno]{amsart}

\usepackage{amsfonts}
\usepackage{amsmath}
\usepackage{amssymb}
\usepackage{mathtools}
\usepackage{enumitem}
\usepackage{xcolor}
\usepackage{graphicx}
\usepackage{bm}
\usepackage[square,numbers,sort&compress]{natbib}

\usepackage{hyperref}
\hypersetup{colorlinks=true,linkcolor=blue,citecolor=red}
\allowdisplaybreaks
\newtheorem{theorem}{Theorem}[section]
\newtheorem{lemma}[theorem]{Lemma}
\newtheorem{corollary}[theorem]{Corollary}
\newtheorem{proposition}[theorem]{Proposition}

\theoremstyle{definition}

\numberwithin{equation}{section}

\newcommand{\dist}{\operatorname{dist}}

\newcommand{\loc}{\operatorname{loc}}
\newcommand{\osc}{\operatorname*{osc}}
\renewcommand{\div}{\operatorname{div}}

\begin{document}
\title[Optimal gradient regularity under axial symmetry]{Optimal gradient regularity and the $C^{p'}$-regularity conjecture under axial symmetry}

\author{Jehan Oh}\address{Department of Mathematics, Kyungpook National University, Daegu, 41566, Republic of Korea} \email{jehan.oh@knu.ac.kr}

\date{December 20, 2026}

\begin{abstract}
This paper is concerned with the optimal H\"older regularity of the gradients
of axially symmetric $p$-harmonic functions for $p>2$ in dimension $n\geq3$.
We establish that the planar exponent of Iwaniec and Manfredi is optimal for
arbitrary pairs of points, while the optimal exponent at points of the axis is
strictly larger. It is also shown that the latter determines the exact growth
threshold in a Liouville type theorem. In the plane, the uniform gradient
estimate with the optimal exponent is obtained for every $p>2$ without any
symmetry assumption. Moreover, we prove that the natural gradient is
continuously differentiable under axial symmetry and give an independent proof
of the $C^{p'}$-regularity conjecture for axially symmetric solutions.
\end{abstract}
\maketitle

\section{Introduction}\label{section 1}

In this paper, we study how the oscillation of the gradient of an axially
symmetric $p$-harmonic function between two points depends on the position of
these points relative to the axis of symmetry. When one of the points lies on
the axis, the optimal decay rate is determined by a homogeneous solution,
whereas planar solutions impose a different restriction far from the axis. We
prove that the two rates are different for all $n\geq3$ and $p>2$, and we
obtain estimates with both of the optimal exponents. In the case of the
$p$-Poisson equation with bounded right-hand side, we establish the sharp
gradient estimate of order $1/(p-1)$ uniformly up to the axis and across it.

A function $u$ on an open set $\Omega\subset\mathbb{R}^{n}$ is called axially
symmetric about a line $\ell$ if $u(x)=u(y)$ for all points $x,y\in\Omega$
having the same orthogonal projection onto $\ell$ and the same distance from
$\ell$. Choosing coordinates so that $\ell$ is the $x_n$-axis, we write
\[
 x=(x',x_n),\qquad \rho=|x'|,\qquad z=x_n,\qquad u(x)=U(\rho,z).
\]
The function $U$ is referred to as the meridional profile of $u$. As usual, by
a $p$-harmonic function, we mean a weak solution of $\div(|Du|^{p-2}Du)=0$,
and $p'=p/(p-1)$ denotes the conjugate exponent of $p$. For $p>2$, the sharp
H\"older exponent for the gradients of $p$-harmonic functions in the plane was
determined by Iwaniec and Manfredi \cite{IM89}, and we denote it by
\begin{equation}\label{eq: planar exponent}
 \beta_2=\beta_2(p): =\frac{p+\sqrt{p^{2}+12(p-1)}}{6(p-1)} .
\end{equation}

When a scale-invariant gradient estimate of order $\beta$ is applied on balls
with radii tending to infinity, one sees that every entire $p$-harmonic
function of growth $o(|x|^{1+\beta})$ must be affine. In the plane, the sharp
growth threshold $1+\beta_2$ was stated by \mbox{Kilpel\"ainen}, Shahgholian,
and Zhong \cite[Theorem 2.5]{KSZ07}. The scaling argument at this exponent
needs a uniform estimate, which we prove in Theorem~\ref{thm:planar}. In
higher dimensions, the classical gradient estimates yield a growth gap
\cite[Theorem 2.1]{KSZ07}. For axially symmetric functions, we determine the
exact threshold from an estimate that is centered at points of the axis.

We first recall the homogeneous solution of Kauranen and
Siltakoski \cite{KS26}, whose degree turns out to be this threshold. For
$x\ne0$, set $\theta=\arccos(x_n/|x|)$. The solution has the form
\begin{equation}\label{eq: KS function}
 u_0(x)=|x|^{k} f(\theta)\quad(x\ne0),\qquad u_0(0)=0.
\end{equation}
Here, the degree $k>1$ is still to be determined, and the angular factor $f$,
which depends on $k$, is normalized by $f(0)=1$. On $[0,\pi/2]$, we write
$f=q\cos\psi$ and $f'=-kq\sin\psi$, where $q>0$ and the phase $\psi$ is
continuous with $\psi(0)=0$. By \cite{KS26}, there is a unique degree $k>1$
that satisfies the equatorial phase condition
\[
 \psi(\pi/2)=\pi .
\]
We denote this degree by $k_n(p)$. The condition implies $f'(\pi/2)=0$, so
that $f$ can be reflected across the equator, and it selects the first
solution obtained in this way
\cite[Lemma 2.2, equation (3.1), and Remark 3.1]{KS26}. For this degree, we
have $f\in C^{2}([0,\pi])$ and $f(\pi-\theta)=f(\theta)$, and $u_0$ is
$p$-harmonic in $\mathbb{R}^{n}$ with no critical point other than the
origin \cite[Theorem 1.1]{KS26}.

We write
$$
\osc_E u=\sup_E u-\inf_E u\qquad\text{and}\qquad B_R=B_R(0).
$$
The auxiliary exponent $\beta_{*}=\beta_{*}(n,p)$ in part \textup{(i)} of the
following theorem is defined in \eqref{def: beta star} and characterized by
the cubic equation \eqref{eq: cubic}.

\begin{theorem}[Sharp growth and regularity at the axis]\label{thm: sharp}
Let $n\geq3$ and $p>2$. Set $k=k_n(p)$ and $\bar\beta=k-1$.
\begin{enumerate}[label=\textup{(\roman*)}]
\item\label{item: degree} The degree $k$ satisfies
\[
 \max\{p',4/3\}<1+\beta_{*}<k<2
 \qquad\text{and}\qquad 1+\beta_2<k .
\]
\item\label{item: sharp Liouville} Let $u$ be an entire $p$-harmonic
function axially symmetric about a line. Then
\begin{equation}\label{eq: axial liminf}
 u\ \text{is affine}\quad\Longleftrightarrow\quad
 \liminf_{R\to\infty} R^{-k}\osc_{B_R}u=0 .
\end{equation}
In particular, $u$ is affine if $u(x)=o(|x|^{k})$ as $|x|\to\infty$.
\item\label{item: sharp local} Let $\ell$ be a line, $a\in\ell$, and
$R>0$. Suppose that $v$ is $p$-harmonic in $B_{2R}(a)$ and axially
symmetric about $\ell$. Set
$$
M=\sup_{B_{3R/2}(a)}|Dv|.
$$
Taking $\ell$ as the $x_n$-axis, write $a=(0,z_0)$ and
$v(x)=V(|x'|,x_n)$. There is a constant $C=C(n,p)$ such that
\begin{equation}\label{eq: main transverse}
 |\partial_\rho V(\rho,z_0)|\le C M
 \left(\frac{\rho}{R}\right)^{\bar\beta}\qquad(0<\rho<R)
\end{equation}
and
\begin{equation}\label{eq: main axial}
 \sup_{B_r(a)}|Dv-Dv(a)|\le C M
 \left(\frac{r}{R}\right)^{\bar\beta}\qquad(0<r\le R).
\end{equation}
The exponent $\bar\beta$ is optimal in both estimates.
\end{enumerate}
\end{theorem}

In Theorem \ref{thm: sharp} \ref{item: sharp Liouville}, the condition
$o(|x|^{k})$ cannot be replaced by $O(|x|^{k})$. To see this, we consider the
solution $u_0$ in \eqref{eq: KS function}. Since it is homogeneous of degree
$k$, we have
$$
\osc_{B_R}u_0=R^{k}\osc_{B_1}u_0\qquad\text{and}\qquad \osc_{B_1}u_0>0.
$$
Thus, $u_0$ is not affine, although it is of order $O(|x|^{k})$. More
generally, it follows from \eqref{eq: axial liminf} that, for every non-affine
solution $u$ in this class, there is a constant $c(u)>0$ such that
$\osc_{B_R}u\geq c(u)R^{k}$ for all sufficiently large $R$. We point out that
only the center $a$ in \eqref{eq: main axial} is required to lie on the axis,
whereas the other point can be chosen arbitrarily in $B_r(a)$. An integration
of this estimate along the segment from $a$ to $x$ yields the pointwise
expansion
\[
 |v(x)-v(a)-Dv(a)\cdot(x-a)|
 \le C M R^{1-k}|x-a|^{k}\qquad (x\in B_R(a)).
\]

The situation changes when arbitrary pairs of points are considered. As the
next theorem shows, the optimal exponent becomes strictly smaller if the
estimate is required to be uniform with respect to the position of the axis.
Without any symmetry assumption, the endpoint estimate was obtained in
\cite{Oh26} in each fixed dimension, provided that $p>2$ is sufficiently close
to $2$. In the axially symmetric case, we are able to prove it in the full
range $p>2$.

\begin{theorem}[Optimal gradient regularity]\label{thm:uniform}
Let $n\geq3$ and $p>2$, and let $u$ be a $p$-harmonic function in
$B_{2R}(x_0)\subset\mathbb{R}^{n}$ that is axially symmetric about a line
$\ell$. Then we have
\begin{equation}\label{eq:uniform}
 [Du]_{C^{0,\beta_2}(B_R(x_0))}
 \leq C(n,p) R^{-1-\beta_2}\osc_{B_{2R}(x_0)} u .
\end{equation}
The constant does not depend on the relative position of the ball and the
axis. Moreover, if $\gamma\in(\beta_2,1]$, then the analogue of
\eqref{eq:uniform} with $\beta_2$ replaced by $\gamma$ does not hold with any
constant depending only on $n$, $p$, and $\gamma$.
\end{theorem}

Here, optimality is understood with respect to estimates that are uniform in
the ratio $\dist(x_0,\ell)/R$. Its proof is based on the construction of
axially symmetric solutions on balls of a fixed radius whose distance to the
axis tends to infinity. After a translation, the meridional profiles of these
solutions converge to a planar homogeneous solution of degree $1+\beta_2$.

To explain the role of the plane, we consider a ball of radius $r$ whose
center is at distance $\delta\geq 2r$ from the axis. After rescaling, the
meridional equation takes the form
\[
 \div\bigl((1+d x_1)^{n-2}|\nabla V|^{p-2}\nabla V\bigr)=0,
 \qquad d=r/\delta .
\]
For this equation, we shall prove in Theorem~\ref{thm:disk} a gradient
estimate of order $\beta_2$ that is uniform in $0\leq d\leq1/2$. Note that the
case $d=0$ corresponds to the planar $p$-Laplace equation.

It was shown by Iwaniec and Manfredi \cite{IM89} that every $p$-harmonic
function in the plane is locally of class $C^{1,\beta_2}$, although the
H\"older seminorm may a priori depend on the individual solution. Sobral,
Teixeira, and Urbano \cite[Corollary 1.2]{STU26} obtained uniform interior
estimates for every $\beta<\beta_2$. However, the constants may deteriorate as
$\beta$ approaches $\beta_2$, and for this reason their argument does not
cover the endpoint. The next theorem provides the uniform estimate with the
sharp exponent for every $p>2$.

\begin{theorem}[Planar endpoint estimate]\label{thm:planar}
Let $p>2$ and $R>0$, and let $V$ be a $p$-harmonic function in a disk
$D_{2R}(y_0)\subset\mathbb{R}^{2}$. Then we have
\begin{equation}\label{eq:planar-endpoint}
 [\nabla V]_{C^{0,\beta_2}(D_R(y_0))}
 \leq C(p)R^{-1-\beta_2}\osc_{D_{2R}(y_0)}V ,
\end{equation}
where $\beta_2=\beta_2(p)$ is the exponent given by
\eqref{eq: planar exponent}. Moreover, this exponent is optimal.
\end{theorem}

The exponent in \eqref{eq:planar-endpoint} cannot be improved because there is
a planar homogeneous solution of degree $1+\beta_2$.

Theorem~\ref{thm:uniform} also implies the differentiability of the
natural gradient $\mathcal{V}(Du)$, where $\mathcal{V}(\xi): =|\xi|^{(p-2)/2}\xi$.
The key inequality is $p\beta_2/2>1$. Indeed, $\lambda=1/\beta_2$ is the
positive root of $X^{2}+pX-3(p-1)=0$, and the polynomial takes the
value $3(p-2)^{2}/4>0$ at $p/2$.

\begin{corollary}\label{cor:natural}
Under the assumptions of Theorem \ref{thm:uniform}, set
$$
G=\mathcal{V}(Du)\qquad\text{and}\qquad \mu=\min\Bigl\{1,\frac{p\beta_2}{2}-1\Bigr\}.
$$
Then $G\in C^{1,\mu}_{\loc}(B_{2R}(x_0))$ and $DG=0$ on $\{Du=0\}$.
Moreover,
\begin{equation}\label{eq:natural}
 R\sup_{B_R(x_0)}|DG|
 +R^{1+\mu}[DG]_{C^{0,\mu}(B_R(x_0))}
 \leq C(n,p)\bigl(R^{-1}\osc_{B_{2R}(x_0)}u\bigr)^{p/2}.
\end{equation}
\end{corollary}

For scalar, axially symmetric solutions and $p>2$, this proves the $C^{1}$
regularity asserted in the conjecture of Balci, Diening, and
Weimar \cite{BDW20}. This regularity fails in general for $1<p<2$ close to
$2$. In this range, Kauranen and Siltakoski \cite{KS26} constructed axially
symmetric examples in dimensions $n\geq3$ whose natural gradient is not
differentiable at the origin.

We also prove a second Liouville theorem, whose proof uses only the transverse
derivative. It allows less growth than Theorem~\ref{thm: sharp}, but it yields
an explicit lower bound for $k_n(p)$, and we will use it to prove the
regularity estimate for the $p$-Poisson equation. For $\beta,\tau\in[0,1]$, set
\begin{equation}\label{def: Phi}
\begin{aligned}
\Phi_\beta(\tau): ={}&-\beta(1-\beta)\bigl(1+(p-2)\tau\bigr)-(n-2)(1-\beta)\\
&+\frac{2(p-2)\tau(1-\tau)}{1+(p-2)(1-\tau)}\,\beta(p\beta+n-2),
\end{aligned}
\end{equation}
and define
\begin{equation}\label{def: beta star}
\beta_{*}=\beta_{*}(n,p): =\sup\bigl\{\beta\in(0,1) \;:\; \Phi_\beta(\tau)<0 \ \text{ for every }\tau\in[0,1]\bigr\}.
\end{equation}
For $n\geq3$, the set on the right-hand side is nonempty, because
$\Phi_\beta(\tau)\to-(n-2)$ uniformly in $\tau\in[0,1]$ as $\beta\to0$. We
show in the next theorem that $\beta_{*}$ is a root of an explicit cubic and
that it is strictly larger than both $\frac{1}{p-1}$ and $\frac{1}{3}$. The
theorem also contains the Liouville property, under axial symmetry, for every
growth order $1+\sigma$ with $\sigma<\beta_{*}$.

\begin{theorem}\label{thm: gap}
Let $n\geq 3$ and $p>2$. Define $\beta_{*}$ by \eqref{def: beta star}.
\begin{enumerate}[label=\textup{(\roman*)}]
\item\label{item: gap} We have
$$
\max\Bigl\{\frac{1}{p-1},\ \frac{1}{3}\Bigr\}<\beta_{*}<1.
$$
Moreover, $\beta_{*}$ is the unique root in $(\frac{1}{3},1)$ of the cubic equation
\begin{equation}\label{eq: cubic}
\begin{aligned}
&(n-2)\bigl((9p-10)\beta^{2}-(6p-4)\beta+p-2\bigr)\\
&\qquad+\beta\bigl((3p-4)\beta-p\bigr)\bigl((3p-2)\beta-(p-2)\bigr)=0.
\end{aligned}
\end{equation}
\item\label{item: Liouville} Let $u$ be a $p$-harmonic function in
$\mathbb{R}^{n}$, axially symmetric about a line. If there exist $C_0>0$
and $\sigma\in[0,\beta_{*})$ such that
\begin{equation}\label{cond: growth}
|u(x)|\leq C_0(1+|x|)^{1+\sigma}\quad\text{for every }x\in\mathbb{R}^{n},
\end{equation}
then $u$ is affine.
\end{enumerate}
\end{theorem}

Thus, an entire axially symmetric $p$-harmonic function is affine as soon as
it satisfies one of the bounds $O(|x|^{p'})$ and $O(|x|^{4/3})$. For each
fixed $n$, the growth orders $1+\beta_{*}$ tend to $4/3$ as $p\to\infty$,
since Lemma~\ref{lem: large p} gives
$$
\lim_{p\to\infty}\beta_{*}(n,p)=\frac{1}{3}.
$$
The number $4/3$ is also the limit of the sharp planar growth orders in
\cite[Theorem 2.5]{KSZ07} and the degree of Aronsson's $\infty$-harmonic
function $|x_1|^{4/3}-|x_2|^{4/3}$ \cite{Aro84}. In the plane, there is an
explicit formula for the sharp degree. In higher dimensions, we work instead
with the ordinary differential equation for the angular factor in
\eqref{eq: KS function}. For $p=2$, the corresponding degree is $2$ by
\cite[Lemma 4.1]{KS26}.

Our next result concerns the inhomogeneous equation, to which we apply the
growth gap. Let $\Omega\subset\mathbb{R}^{n}$ be an open set and
$f\in L^{\infty}_{\loc}(\Omega)$, and consider
\begin{equation}\label{eq: p-Poisson}
 -\Delta_p u: =-\div\bigl(|Du|^{p-2}Du\bigr)=f\quad\text{in }\Omega.
\end{equation}
Classical gradient estimates, due to Ural'tseva \cite{Ura68},
Uhlenbeck \cite{Uhl77}, Evans \cite{Eva82}, and Lewis \cite{Lew83} for
$p$-harmonic functions and to DiBenedetto \cite{DiB83} and
Tolksdorf \cite{Tol84} for more general equations, yield
$u\in C^{1,\eta}_{\loc}(\Omega)$ for some $\eta=\eta(n,p)>0$.
The $C^{p'}$-regularity conjecture asks whether one can take
$\eta=1/(p-1)$ for $p>2$. This exponent is optimal, since
\[
  \Delta_p(|x|^{p'})=n(p')^{p-1},\qquad
  \bigl|D(|x|^{p'})\bigr|=p'|x|^{1/(p-1)}.
\]

In the plane, the sharp exponent \eqref{eq: planar exponent} strictly
exceeds $1/(p-1)$. A quantitative improvement over $1/(p-1)$ follows
from the work of Baernstein and Kovalev \cite{BK05}.
Ara\'ujo, Teixeira, and Urbano \cite{ATU17} used this improvement to prove the
conjecture in the plane. An alternative proof is due to da Silva \cite{dS26},
and Lindgren and Lindqvist \cite{LL17} studied right-hand sides in Lebesgue
spaces.

In higher dimensions, the first results were partial. Ara\'ujo, Teixeira, and
Urbano \cite{ATU18} considered classes of functions that are stable under
rescaling and $C^{1}$ convergence. They showed that an improved estimate for
$p$-harmonic functions in such a class implies the conjectured pointwise
expansion, and they also treated radial solutions. Given any fixed
$\gamma<1$, Pimentel, Rampasso, and Santos \cite{PRS20} proved $C^{1,\gamma}$
estimates for all $p>2$ sufficiently close to $2$. The conjectured estimate
itself is due to Lee and Lee \cite{LL26} for $p$ near $2$, to Ma, Wang, and
Zhu \cite{MWZ26} for large $p$, and to Behn, Diening, and Nowak \cite{BDN26}
in the ranges
$$
n=3,\quad 2<p\leq\frac{23}{4}\qquad\text{and}\qquad n=4,\quad 2<p\leq\frac{12}{5}.
$$

In the first version of the present paper, the conjecture was proved for every
$p>2$ under the assumption of axial symmetry. Subsequently, a proof for all
$p>2$ without any symmetry assumption was presented by Lee and Oh \cite{LO26},
who also obtained the optimal gradient exponent $(1-n/q)/(p-1)$ for right-hand
sides in $L^{q}$ with $q>n$. We also mention \cite{Hex26}, where a separate
proof has been proposed. Our proof does not rely on either of these two
works, and it is also independent of Theorems~\ref{thm: sharp},
\ref{thm:uniform}, and \ref{thm:planar}. It is a blow-up argument in which we
follow the rescaled axes. If they remain at bounded distance from the origin,
we use the explicit growth gap in Theorem~\ref{thm: gap}. If they escape to
infinity, we apply the planar estimate of \cite{ATU17,BK05}.

\begin{theorem}\label{thm: poisson}
Let $n\geq 3$ and $p>2$. Let $\Omega\subset\mathbb{R}^{n}$ be open and
$f\in L^{\infty}_{\loc}(\Omega)$. Suppose that $u\in W^{1,p}_{\loc}(\Omega)$
solves \eqref{eq: p-Poisson} weakly and is axially symmetric about a line
$\ell\subset\mathbb{R}^{n}$. Then $u\in C^{1,\frac{1}{p-1}}_{\loc}(\Omega)$.
Moreover, there exists a constant $C>0$, depending only on $n$ and $p$, such
that the estimate
\begin{equation}\label{eq: main estimate}
[Du]_{C^{0,\frac{1}{p-1}}(B_R(x_0))}\leq C\left(R^{-p'}\osc_{B_{2R}(x_0)}u+\|f\|_{L^{\infty}(B_{2R}(x_0))}^{\frac{1}{p-1}}\right)
\end{equation}
holds for every ball $B_{2R}(x_0)\subset\subset\Omega$.
\end{theorem}

Since $|x|^{p'}$ is axially symmetric about every line through the origin, the
exponent in \eqref{eq: main estimate} is optimal even in this class. Note that
the center $x_0$ is allowed to lie at an arbitrary distance from the axis.
Away from the axis, the meridional equation can be regarded as a planar
$p$-Poisson equation whose right-hand side is locally bounded. This right-hand
side, however, contains the term $(n-2)|\nabla U|^{p-2}\partial_\rho U/\rho$,
and therefore the planar estimate cannot be applied directly and uniformly as
$\rho\downarrow0$. In the case of $p$-harmonic functions, the exponent at the
axis in \eqref{eq: main axial} is strictly larger than $1/(p-1)$.

Let us briefly describe the main ideas of the proofs, beginning with the two
growth estimates. Theorem~\ref{thm: gap} is proved by comparing the transverse
derivative with a localized power barrier. This comparison is not sufficient
for the sharp exponent in Theorem~\ref{thm: sharp}, for which we have to
change both the function of the gradient and the barrier.

Let $V$ denote the profile of a $p$-harmonic function. Then its transverse
derivative $W=\partial_\rho V$ vanishes on the axis and satisfies an equation
whose zeroth-order term $-(n-2)W/\rho^{2}$ has a favorable sign. The
difficulty lies in the drift term, since it contains the full Hessian of $V$
and may be unbounded near critical points. However, the Hessian is needed only
at points where the difference between $W$ and a barrier attains a positive
maximum, and at such points it can be computed. Indeed, its first row is equal
to the gradient of the barrier, and the remaining entry is determined by the
equation for $V$. If the barrier is chosen as a power of $\rho$, then the sign
condition reduces to the negativity of the function $\Phi_\beta$ defined in
\eqref{def: Phi}. In this way, we obtain decay of order $\beta$ for every
$\beta<\beta_{*}$, from which Theorem~\ref{thm: gap} follows by scaling.

In order to reach the sharp exponent at the axis, we replace $W$ by a function
of the gradient adapted to the solution $u_0$ in \eqref{eq: KS function}. We
denote by $V_0$ the profile of $-u_0$. It will be shown that $\nabla V_0$ is a
diffeomorphism of the right half-plane onto itself, and this allows us to
define a positively homogeneous function $\mathcal{G}$ of degree one by
\[
 \mathcal{G}(\nabla V_0(\rho,z))=\rho^{\bar\beta}.
\]
The function $Z=\mathcal{G}(\nabla V)$ is then compared with a barrier in the
region where $W>0$. For a power barrier of degree $t$, the two sides of the
contact inequality are equal when $t=\bar\beta$. When $t<\bar\beta$, we derive
a strict inequality from the ordinary differential equation for the angular
part of $\mathcal{G}$, and the gap between the two sides is bounded from below
by a fixed positive multiple of $\bar\beta-t$.

Since a pure power leaves no such gap at the endpoint $t=\bar\beta$, the
logarithmic slope of the barrier is allowed to vary. More precisely, in the
region $0<\rho<\varepsilon(1-z^{2})$, we set $x=\rho/(\varepsilon(1-z^{2}))$
and take as barrier a constant multiple of $x^{\bar\beta}\exp(\gamma(1-x))$,
where $\gamma=\bar\beta/2$. The logarithmic slope of this barrier is less than
$\bar\beta$ by the amount $\gamma x$. If $\varepsilon$ is small, this suffices
to absorb the localization errors, which do not exceed $C\varepsilon x$. A
comparison of small positive powers of $Z$ and of the barrier then leads to
\eqref{eq: main transverse}. Finally, we derive \eqref{eq: main axial} by a
compactness argument, and letting the radius tend to infinity yields
\eqref{eq: axial liminf}.

As for the uniform estimate, we first compare the two exponents by taking the
angle of $\nabla V_0$ as the independent variable in the phase equation. Away
from the axis, the main difficulty is to obtain a bound at $\beta_2$
independent of the weight. We classify the normalized planar limits in the
blow-up argument by analyzing the inverse gradient near infinity. Two flux
integrals recover the size of the leading angular mode independently of its
orientation. On a shrinking annulus, the weight changes the fluxes by too
little to permit a fixed drop in the normalized gradient size. This yields the
estimate at $\beta_2$ on meridional disks. We then combine it with
\eqref{eq: main axial} near the axis.

For bounded right-hand sides, we adapt the blow-up argument of
\cite[Proposition 8.1]{MWZ26} in the spirit of \cite{ART15,ATU17,ATU18}. If
the normalized gradients at the base points remain bounded, the limit is an
entire $p$-harmonic function of growth $O(|x|^{p'})$. Since subtracting an
affine function may destroy symmetry, we track the rescaled axes. If these
axes remain at bounded distance from the origin, then the limit is again
axially symmetric, and Theorem~\ref{thm: gap} can be applied. If they escape
to infinity, then the tangent spaces to the spheres of symmetry at each fixed
point converge, up to a subsequence, to one and the same $(n-2)$-dimensional
subspace. Consequently, the limit is a function of at most two variables, and
it is enough to use the planar estimate of \cite{ATU17,BK05} for some
$\gamma>1/(p-1)$. When the normalized gradients are unbounded, the limit
satisfies a linear equation with constant coefficients.

The paper is organized as follows. In Section \ref{section 2}, we collect some
preliminary results. Sections \ref{section 3} and \ref{section 4} are devoted
to the explicit growth gap and the estimate for bounded right-hand sides,
respectively. The proof of Theorem~\ref{thm: sharp}, including the strict
comparison of the two exponents, is given in Section~\ref{section 5}. In
Section \ref{sec:disk}, we establish the weighted estimate on meridional disks
and derive Theorem \ref{thm:planar} from it. Section
\ref{sec:axial-combination} completes the proofs of Theorem \ref{thm:uniform}
and Corollary \ref{cor:natural}.

\section{Preliminaries}\label{section 2}
Throughout, we assume $p>2$. In the axially symmetric setting, the
ambient dimension is $n\geq3$. Set
$$
\alpha: =\frac{1}{p-1},
$$
so that $p'=1+\alpha$. We write points in $\mathbb{R}^{n}$ as $x=(x',x_n)$,
where $x'\in\mathbb{R}^{n-1}$ and $x_n\in\mathbb{R}$. Let $e_1,\dots,e_n$
denote the standard basis vectors. We write $B_r(x_0)$ for the open ball
in $\mathbb{R}^{n}$ with center $x_0$ and radius $r>0$. We set $B_r: =B_r(0)$.

Let $U$ be a set and let $g$ be a function on $U$ taking values in
$\mathbb{R}$ or a Euclidean space. For $\gamma\in(0,1]$, we write
$$
\osc_U g: =\sup_U g-\inf_U g\qquad\text{and}\qquad [g]_{C^{0,\gamma}(U)}: =\sup_{x,y\in U,\,x\neq y}\frac{|g(x)-g(y)|}{|x-y|^{\gamma}},
$$
where the oscillation is defined only for real-valued functions.
A function $u\in C^{1}(\Omega)$ belongs to $C^{1,\gamma}_{\loc}(\Omega)$ if
$[Du]_{C^{0,\gamma}(B)}<\infty$ for every ball $B\subset\subset\Omega$.
For symmetric matrices $A$ and $H$ of the same size, we denote their
Frobenius inner product by $A:H: =\operatorname{tr}(AH)$. The positive
constant $C$ may vary from line to line. We specify its dependence as needed.

For $m\geq 1$ and $\xi\in\mathbb{R}^{m}$, set $\mathcal{A}(\xi): =|\xi|^{p-2}\xi$.
For a unit vector $\nu\in\mathbb{R}^{m}$, define the $m\times m$ matrices
$$
A_\nu: =I+(p-2)\nu\otimes\nu\qquad\text{and}\qquad P_\nu: =I-\nu\otimes\nu.
$$
Differentiating, we obtain
\begin{equation}\label{eq: derivative of A}
D\mathcal{A}(\xi)=|\xi|^{p-2}A_\nu\quad\text{with }\nu=\frac{\xi}{|\xi|}
\end{equation}
for each $\xi\in\mathbb{R}^{m}\setminus\{0\}$. For every unit vector $\nu\in\mathbb{R}^{m}$
and every $\zeta\in\mathbb{R}^{m}$, we have
\begin{equation}\label{eq: ellipticity}
|\zeta|^{2}\leq A_\nu\zeta\cdot\zeta\leq(p-1)|\zeta|^{2}.
\end{equation}
Let $f\in L^{\infty}_{\loc}(\Omega)$. A function $u\in W^{1,p}_{\loc}(\Omega)$ is a weak
solution of \eqref{eq: p-Poisson} if
$$
\int_\Omega\mathcal{A}(Du)\cdot D\varphi\,dx=\int_\Omega f\varphi\,dx
$$
for every $\varphi\in C_c^{\infty}(\Omega)$. We call $u$ $p$-harmonic in
$\Omega$ if it is a weak solution of \eqref{eq: p-Poisson} for $f\equiv0$.

We will use the following scaling property repeatedly. Suppose $u$ is a
weak solution of \eqref{eq: p-Poisson}. Let $Q$ be an orthogonal matrix
and fix $x_0\in\mathbb{R}^{n}$ and $r,\lambda>0$. In the rescaled domain,
$x\mapsto\lambda^{-1}u(x_0+rQx)$ is a weak solution of the same equation
with right-hand side $x\mapsto r^{p}\lambda^{1-p}f(x_0+rQx)$.

We recall the classical interior estimates in scale-invariant form.
In view of these estimates, we identify each weak solution with its
continuously differentiable representative.

\begin{lemma}\label{lem: classical estimate}
Let $n\geq2$. There exist $\eta\in(0,1)$ and $C>0$, depending only on
$n$ and $p$, such that the following holds. Suppose that
$u\in W^{1,p}(B_R(x_0))$ solves $-\Delta_pu=f$ weakly in $B_R(x_0)$
for some $f\in L^{\infty}(B_R(x_0))$. Then
$u\in C^{1,\eta}_{\loc}(B_R(x_0))$ and
\begin{equation}\label{eq: classical estimate}
\sup_{B_{R/2}(x_0)}|Du|+R^{\eta}[Du]_{C^{0,\eta}(B_{R/2}(x_0))}\leq C\left(\frac{1}{R}\osc_{B_R(x_0)}u+\bigl(R\,\|f\|_{L^{\infty}(B_R(x_0))}\bigr)^{\frac{1}{p-1}}\right).
\end{equation}
\end{lemma}
\begin{proof}
For bounded right-hand sides, the local boundedness of weak solutions follows from
\cite[Theorems 1 and 2]{Ser64} for $p\leq n$ and from Morrey's embedding
for $p>n$. Bounded weak solutions belong to $C^{1,\eta}_{\loc}$; see
\cite[Theorem 1]{Tol84} and also \cite{DiB83}.
More precisely, there are constants $\eta\in(0,1)$ and $C>0$, depending
only on $n$ and $p$, such that
$$
\sup_{B_{1/2}}|D\widetilde{u}|+[D\widetilde{u}]_{C^{0,\eta}(B_{1/2})}\leq C
$$
whenever $\widetilde{u}$ solves $-\Delta_p\widetilde{u}=\widetilde{f}$
weakly in $B_1$ and the bounds $0\leq\widetilde{u}\leq1$ and
$|\widetilde{f}|\leq1$ hold in $B_1$. To deduce \eqref{eq: classical estimate},
we may assume that its right-hand side is finite. Then the number
$$
\lambda: =\osc_{B_R(x_0)}u+R^{p'}\|f\|_{L^{\infty}(B_R(x_0))}^{\frac{1}{p-1}}
$$
is also finite. If $\lambda=0$, then $u$ is constant, and there is nothing to
prove. If $\lambda>0$, we consider the rescaled function
$$
\widetilde{u}(x): =\frac{1}{\lambda}\Bigl(u(x_0+Rx)-\inf_{B_R(x_0)}u\Bigr),\quad x\in B_1,
$$
which takes values in $[0,1]$ and solves
$-\Delta_p\widetilde{u}=\widetilde{f}$ in $B_1$ with
$\widetilde{f}(x)=R^{p}\lambda^{1-p}f(x_0+Rx)$. By the definition of
$\lambda$, we have
$$
\lambda^{p-1}\geq R^{p}\|f\|_{L^{\infty}(B_R(x_0))},
$$
and hence $|\widetilde{f}|\leq1$. Thus, the normalized estimate applies to
$\widetilde{u}$. Since $D\widetilde{u}(x)=R\lambda^{-1}Du(x_0+Rx)$, it takes
the form
$$
\sup_{B_{R/2}(x_0)}|Du|+R^{\eta}[Du]_{C^{0,\eta}(B_{R/2}(x_0))}\leq\frac{C\lambda}{R},
$$
which is \eqref{eq: classical estimate} because $p'-1=\frac{1}{p-1}$.
\end{proof}

Away from their critical points, $p$-harmonic functions are smooth and
satisfy the equation in nondivergence form.

\begin{lemma}\label{lem: smoothness}
Let $v$ be $p$-harmonic in an open set $\Omega\subset\mathbb{R}^{n}$.
Then $v$ is of class $C^{\infty}$ on $\{x\in\Omega \;:\; Dv(x)\neq0\}$,
where it satisfies
\begin{equation}\label{eq: nondivergence form}
\Delta v+(p-2)\frac{D^{2}vDv\cdot Dv}{|Dv|^{2}}=0.
\end{equation}
\end{lemma}
\begin{proof}
Fix $x_0\in\Omega$ satisfying $Dv(x_0)\neq0$. The gradient $Dv$ is
H\"older continuous by Lemma \ref{lem: classical estimate}. We can
therefore choose a ball $B\subset\subset\Omega$ centered at $x_0$ such
that the range of $Dv$ on $B$ lies in a closed ball disjoint from the
origin. For $i\in\{1,\dots,n\}$ and sufficiently small $t\neq0$, the
difference quotient $x\mapsto t^{-1}(v(x+te_i)-v(x))$ weakly solves a
linear equation in divergence form on a smaller ball. The coefficient
matrix,
$$
\int_0^{1}D\mathcal{A}\bigl(Dv(x)+\theta(Dv(x+te_i)-Dv(x))\bigr)\,d\theta,
$$
is uniformly elliptic by \eqref{eq: derivative of A} and
\eqref{eq: ellipticity}. Its H\"older norm admits a bound independent of
$t$ because $D\mathcal{A}$ is smooth away from the origin and $Dv$ is
H\"older continuous. The supremum of $|Dv|$ over $B$ bounds the absolute
values of the difference quotients. The Schauder estimates for equations
in divergence form \cite[Theorem 8.32]{GT01} therefore yield a
$C^{1,\eta}$ bound that is independent of $t$. Passing to the limit, we
conclude that $v$ is of class $C^{2,\eta}$ near $x_0$. Expanding the
divergence in \eqref{eq: p-Poisson} and dividing by $|Dv|^{p-2}$, we
obtain \eqref{eq: nondivergence form}. This equation is uniformly
elliptic near $x_0$, and its coefficients depend smoothly on $Dv$.
We now apply the interior Schauder estimates repeatedly to conclude
that $v$ is smooth; see \cite[Theorem 6.17]{GT01}.
\end{proof}

We turn to axially symmetric functions. For $z_0\in\mathbb{R}$ and $r>0$, let
$$
D_r(z_0): =\bigl\{(\rho,z)\in\mathbb{R}^{2} \;:\; \rho^{2}+(z-z_0)^{2}<r^{2}\bigr\}
$$
be the planar disk centered at $(0,z_0)$, and set $D_r: =D_r(0)$.
Fix a point $a=(0,z_0)\in\mathbb{R}^{n-1}\times\mathbb{R}$ on the $x_n$-axis.
Suppose $v\in C^{1}(B_r(a))$ is axially symmetric about the $x_n$-axis.
Choose a unit vector $\theta_0\in\mathbb{R}^{n-1}$ and define the meridional
profile of $v$ by
$$
V(\rho,z): =v(\rho\theta_0,z),\quad(\rho,z)\in D_r(z_0).
$$
Then $V\in C^{1}(D_r(z_0))$. By axial symmetry, $V$ is even in $\rho$ and
$v(x',x_n)=V(|x'|,x_n)$ for $x\in B_r(a)$. By
$\nabla=(\partial_\rho,\partial_z)$ and $\nabla^{2}$, we denote the gradient
and the Hessian, respectively, with respect to the variables $(\rho,z)$. If
$x\in B_r(a)$ and $x'\neq0$, then the chain rule yields
\begin{equation}\label{eq: gradient in cylindrical coordinates}
Dv(x)=\Bigl(\partial_\rho V(|x'|,x_n)\frac{x'}{|x'|},\ \partial_zV(|x'|,x_n)\Bigr),
\end{equation}
and it follows by continuity that $|Dv(x)|=|\nabla V(|x'|,x_n)|$ for all
$x\in B_r(a)$. The transverse derivative
$$
W: =\partial_\rho V
$$
is a continuous function in $D_r(z_0)$ and is odd with respect to $\rho$. In
particular, we have
\begin{equation}\label{eq: W vanishes on the axis}
W(0,z)=0\quad\text{whenever }(0,z)\in D_r(z_0).
\end{equation}
If $v$ is $p$-harmonic, then $V$ and $W$ satisfy the following equations away
from the axis and the critical points.

\begin{lemma}\label{lem: meridional equations}
Fix $a=(0,z_0)$ and $r>0$. Suppose $v$ is $p$-harmonic in $B_r(a)$
and axially symmetric about the $x_n$-axis. Denote its meridional
profile by $V$ and set $W=\partial_\rho V$. Then $V$ is of class
$C^{\infty}$ on the open set
$$
G: =\bigl\{(\rho,z)\in D_r(z_0) \;:\; \rho>0,\ \nabla V(\rho,z)\neq0\bigr\}.
$$
Set $\nu: =\frac{\nabla V}{|\nabla V|}\in\mathbb{R}^{2}$. Then the equations
\begin{equation}\label{eq: equation for V}
A_\nu:\nabla^{2}V+\frac{n-2}{\rho}W=0
\end{equation}
and
\begin{equation}\label{eq: equation for W}
A_\nu:\nabla^{2}W+\frac{n-2}{\rho}\partial_\rho W+b\cdot\nabla W-\frac{n-2}{\rho^{2}}W=0\qquad\text{with}\qquad b: =\frac{2(p-2)}{|\nabla V|}P_\nu\nabla^{2}V\nu
\end{equation}
hold in $G$.
\end{lemma}
\begin{proof}
If $(\rho,z)\in G$, then \eqref{eq: gradient in cylindrical coordinates}
shows that $Dv(x)\neq0$ at the points $x\in B_r(a)$ with
$(|x'|,x_n)=(\rho,z)$. Lemma \ref{lem: smoothness} therefore implies that $V$
is smooth in $G$. For $x'\neq0$, we differentiate the identity
$v(x)=V(|x'|,x_n)$ twice and find
$$
\Delta v=\partial_{\rho\rho}V+\frac{n-2}{\rho}\partial_\rho V+\partial_{zz}V\qquad\text{and}\qquad D^{2}vDv\cdot Dv=\nabla^{2}V\nabla V\cdot\nabla V,
$$
where both right-hand sides are evaluated at $(\rho,z)=(|x'|,x_n)$. With
these formulas, equation \eqref{eq: nondivergence form} becomes
$$
\operatorname{tr}\nabla^{2}V+(p-2)\nabla^{2}V\nu\cdot\nu+\frac{n-2}{\rho}\partial_\rho V=0,
$$
which is \eqref{eq: equation for V}. For the second equation, we
differentiate \eqref{eq: equation for V} with respect to $\rho$.
Since $\partial_\rho\nabla V=\nabla W$, we have
$$
\partial_\rho\nu=\frac{\nabla W}{|\nabla V|}-\frac{(\nu\cdot\nabla W)\nabla V}{|\nabla V|^{2}}=\frac{P_\nu\nabla W}{|\nabla V|}.
$$
Hence,
$$
(\partial_\rho A_\nu):\nabla^{2}V=(p-2)\bigl(\partial_\rho\nu\otimes\nu+\nu\otimes\partial_\rho\nu\bigr):\nabla^{2}V=2(p-2)\nabla^{2}V\nu\cdot\partial_\rho\nu=b\cdot\nabla W,
$$
where the last equality follows from the symmetry of $P_\nu$.
Combining this identity with $\partial_\rho\nabla^{2}V=\nabla^{2}W$ and
$$
\partial_\rho\Bigl(\frac{W}{\rho}\Bigr)=\frac{\partial_\rho W}{\rho}-\frac{W}{\rho^{2}},
$$
we obtain \eqref{eq: equation for W}.
\end{proof}

\section{Decay of the transverse derivative and the growth gap}\label{section 3}
We begin the proof of Theorem \ref{thm: gap} by studying the function
$\Phi_\beta$ defined in \eqref{def: Phi}. For the barrier argument, we
extend $\Phi_\beta$ to a function of two variables. For
$\beta,s,\tau\in[0,1]$, define
\begin{equation}\label{def: F}
\begin{aligned}
F_\beta(s,\tau): ={}&-s\beta(1-\beta)\bigl(1+(p-2)\tau\bigr)-(n-2)(1-s\beta)\\
&+\frac{2(p-2)\tau(1-\tau)}{1+(p-2)(1-\tau)}\,s\beta(ps\beta+n-2),
\end{aligned}
\end{equation}
so that $F_\beta(1,\tau)=\Phi_\beta(\tau)$ and $F_\beta(0,\tau)=-(n-2)$.
The next lemma shows that $F_\beta$ is uniformly negative for each fixed
$\beta<\beta_{*}$.

\begin{lemma}\label{lem: negativity}
For each $\beta\in(0,\beta_{*})$, we have
$$
\kappa_\beta: =-\max_{s,\tau\in[0,1]}F_\beta(s,\tau)>0.
$$
\end{lemma}
\begin{proof}
For each fixed $\tau\in[0,1]$, the expression $\Phi_\beta(\tau)$ is a quadratic
polynomial in $\beta$ whose leading coefficient
$$
1+(p-2)\tau+\frac{2p(p-2)\tau(1-\tau)}{1+(p-2)(1-\tau)}
$$
is positive. Hence, it is convex in $\beta$, and its value at $\beta=0$ is
$\Phi_0(\tau)=-(n-2)<0$. Now let $\beta\in(0,\beta_{*})$. By the definition
of $\beta_{*}$, there is $\beta_1\in(\beta,1)$ such that
$\Phi_{\beta_1}(\tau)<0$ for all $\tau\in[0,1]$, and convexity yields
$$
\Phi_\beta(\tau)\leq\max\{\Phi_0(\tau),\Phi_{\beta_1}(\tau)\}<0\quad\text{for every }\tau\in[0,1].
$$
Since $\Phi_\beta$ is continuous, its maximum over $[0,1]$ is also negative.

It remains to include the variable $s$. For fixed $\beta$ and $\tau$, the map
$s\mapsto F_\beta(s,\tau)$ is a polynomial of degree at most two, and its
coefficient of $s^{2}$ is nonnegative. We can therefore use convexity once
more to obtain
$$
F_\beta(s,\tau)\leq\max\{F_\beta(0,\tau),F_\beta(1,\tau)\}=\max\{-(n-2),\Phi_\beta(\tau)\}
$$
for all $s\in[0,1]$. Since $n\geq3$, the right-hand side is bounded from above
by a negative constant independent of $s$ and $\tau$, and the lemma follows.
\end{proof}

\begin{proof}[Proof of Theorem \ref{thm: gap} \ref{item: gap}]
We begin with the inequality $\beta_{*}>\alpha=\frac{1}{p-1}$. For
$\beta=\alpha$, the identities $(p-2)\alpha=1-\alpha$ and $p\alpha=1+\alpha$
allow us to factor out $1-\alpha$ in \eqref{def: Phi}, and we find
$$
\Phi_\alpha(\tau)=(1-\alpha)\left(-\alpha\bigl(1+(p-2)\tau\bigr)-(n-2)+\frac{2\tau(1-\tau)}{1+(p-2)(1-\tau)}(n-1+\alpha)\right).
$$
Here, $2\tau(1-\tau)\leq\frac{1}{2}$ and $1+(p-2)(1-\tau)\geq1$, so that
$$
\Phi_\alpha(\tau)\leq(1-\alpha)\Bigl(-\alpha-(n-2)+\frac{n-1+\alpha}{2}\Bigr)=-\frac{(1-\alpha)(n-3+\alpha)}{2}<0
$$
for every $\tau\in[0,1]$, where the last inequality follows from $n\geq3$.
Since $(\beta,\tau)\mapsto\Phi_\beta(\tau)$ is uniformly continuous on
$[0,1]\times[0,1]$, there is $\beta\in(\alpha,1)$ such that $\Phi_\beta$ is
still negative on $[0,1]$. This proves $\beta_{*}>\alpha$.

The inequality $\beta_{*}>\frac{1}{3}$ can be proved in a similar way.
Choosing $\beta=\frac{1}{3}$ in \eqref{def: Phi}, writing $y=1-\tau$, and
multiplying by the positive factor $1+(p-2)y$, we obtain after simplification
$$
\bigl(1+(p-2)y\bigr)\Phi_{\frac{1}{3}}(1-y)=-\frac{2}{9}\Bigl(3n-5+(p-2)\bigl((1-y)^{2}+(3n-5)y^{2}\bigr)\Bigr)
$$
for $y\in[0,1]$. Since $n\geq3$ and $p>2$, the right-hand side is negative. It
follows that $\Phi_{1/3}<0$ on $[0,1]$, and by uniform continuity the same is
true for $\Phi_\beta$ with some $\beta>\frac{1}{3}$. This implies
$\beta_{*}>\frac{1}{3}$. As for the upper bound, a direct computation gives
$$
\Phi_1\Bigl(\frac{1}{2}\Bigr)=\frac{(p-2)(p+n-2)}{p}>0,
$$
and by continuity we have $\Phi_\beta(\frac{1}{2})>0$ for all $\beta$
sufficiently close to $1$. Therefore, $\beta_{*}<1$.

We next derive the cubic equation \eqref{eq: cubic}. Let $N(\beta)$ denote its
left-hand side. A direct expansion shows that, for $\beta\in(0,1)$ and
$y\in[0,1]$,
$$
\bigl(1+(p-2)y\bigr)\Phi_\beta(1-y)=c_2y^{2}+c_1y+c_0,
$$
where
\begin{align*}
c_2&: =-(p-2)\beta\bigl((3p-2)\beta+2n-p-2\bigr),\\
c_1&: =(p-2)\bigl((3p-2)\beta^{2}+(3n-p-4)\beta-(n-2)\bigr),\\
c_0&: =-(1-\beta)\bigl((p-1)\beta+n-2\bigr),
\end{align*}
and the discriminant in $y$ is
$$
c_1^{2}-4c_2c_0=(p-2)(p\beta+n-2)N(\beta).
$$
Set $\beta=\beta_{*}$. By Lemma \ref{lem: negativity} and continuity,
$\Phi_{\beta_{*}}\leq0$ on $[0,1]$. In fact, $\Phi_{\beta_{*}}$ attains a
maximum of zero on $[0,1]$. Otherwise, uniform continuity would imply
$\Phi_\beta<0$ on $[0,1]$ for some $\beta\in(\beta_{*},1)$, contradicting
the definition of $\beta_{*}$. The maximum must occur in $(0,1)$ since both
$$
\Phi_{\beta_{*}}(0)=-(1-\beta_{*})(\beta_{*}+n-2)
\qquad\text{and}\qquad \Phi_{\beta_{*}}(1)=-(1-\beta_{*})\bigl((p-1)\beta_{*}+n-2\bigr)
$$
are negative.
Thus, the polynomial $c_2y^{2}+c_1y+c_0$ is nonpositive on $[0,1]$
and vanishes at some point in $(0,1)$. Its derivative also vanishes
there. Hence, $c_1^{2}-4c_2c_0=0$, so $N(\beta_{*})=0$.

For uniqueness, recall that $N$ is a cubic polynomial with positive
leading coefficient $(3p-4)(3p-2)$. We have $N(0)=(n-2)(p-2)>0$ and
$$
N\Bigl(\frac{1}{3}\Bigr)=-\frac{16(3n-5)}{27}<0\qquad\text{and}\qquad N(1)=4(p-2)(n+p-2)>0.
$$
By the intermediate value theorem, $N$ has at least one zero in each of
the intervals $(-\infty,0)$, $(0,\frac{1}{3})$, and $(\frac{1}{3},1)$. Since
the polynomial is cubic, each of these zeros is unique in its interval.
In particular, $\beta_{*}$ is the unique zero of $N$ in $(\frac{1}{3},1)$.
\end{proof}

The next lemma shows that the lower bound $\beta_{*}>\frac{1}{3}$ is
asymptotically sharp as $p\to\infty$.

\begin{lemma}\label{lem: large p}
For each fixed $n\geq3$, we have $\beta_{*}(n,p)\to\frac{1}{3}$ as $p\to\infty$.
\end{lemma}
\begin{proof}
By Theorem \ref{thm: gap} \ref{item: gap}, it suffices to prove that
$$
\limsup_{p\to\infty}\beta_{*}(n,p)\leq\frac{1}{3}.
$$
Fix $\beta\in(\frac{1}{3},1)$. Setting $\tau=\frac{1}{2}$ in \eqref{def: Phi}, we obtain
$$
\Phi_\beta\Bigl(\frac{1}{2}\Bigr)=-\frac{\beta(1-\beta)}{2}\,p-(n-2)(1-\beta)+\frac{p-2}{p}\,\beta(p\beta+n-2),
$$
so
$$
\lim_{p\to\infty}\frac{1}{p}\,\Phi_\beta\Bigl(\frac{1}{2}\Bigr)=-\frac{\beta(1-\beta)}{2}+\beta^{2}=\frac{\beta(3\beta-1)}{2}>0.
$$
Hence, $\Phi_\beta(\frac{1}{2})>0$ if $p$ is sufficiently large, and then
$\beta_{*}(n,p)\leq\beta$ by Lemma \ref{lem: negativity}. The claim follows
because $\beta\in(\frac{1}{3},1)$ was arbitrary.
\end{proof}

The main estimate of this section says that the transverse derivative of an
axially symmetric $p$-harmonic function decays as a power of the distance to
the axis, with any positive exponent below $\beta_{*}$.

\begin{proposition}\label{prop: decay}
Fix $\beta\in(0,\beta_{*})$. There exists $\varepsilon\in(0,\frac{1}{4}]$,
depending only on $n$, $p$, and $\beta$, such that the following estimate
holds. Let $a=(0,z_0)$ lie on the $x_n$-axis and let $R>0$. Suppose that
$v$ is $p$-harmonic in $B_{2R}(a)$ and axially symmetric about the
$x_n$-axis. Denote its meridional profile by $V$. Then
\begin{equation}\label{eq: decay}
|\partial_\rho V(\rho,z_0)|\leq\Bigl(\frac{\rho}{\varepsilon R}\Bigr)^{\beta}\sup_{B_{3R/2}(a)}|Dv|\quad\text{for }0<\rho<\varepsilon R.
\end{equation}
\end{proposition}
\begin{proof}
We first reduce the proof to the case $a=0$ and $R=1$. The rescaled function
$x\mapsto R^{-1}v(a+Rx)$ is $p$-harmonic in $B_2$ and axially symmetric about
the $x_n$-axis. Its gradient at $x$ is $Dv(a+Rx)$, and its meridional profile
is $(\rho,z)\mapsto R^{-1}V(R\rho,z_0+Rz)$. Hence, we may assume that $a=0$ and
$R=1$. Set
$$
M: =\sup_{B_{3/2}}|Dv|,
$$
which is finite by Lemma \ref{lem: classical estimate}. If $M=0$, then the
estimate is immediate, so we may assume $M>0$. Let $W=\partial_\rho V$ and
$h(z): =1-z^{2}$. For $\varepsilon\in(0,\frac{1}{4}]$ to be chosen below, we
define the domain
$$
E: =\bigl\{(\rho,z)\in\mathbb{R}^{2} \;:\; |z|<1,\ 0<\rho<\varepsilon h(z)\bigr\}
$$
and the barrier
$$
\psi(\rho,z): =M\Bigl(\frac{\rho}{\varepsilon h(z)}\Bigr)^{\beta},\quad(\rho,z)\in E.
$$
Since $\varepsilon\leq\frac{1}{4}$, the closure of $E$ lies in $D_{3/2}$.
We therefore have $|W|\leq|\nabla V|\leq M$ on the closure of $E$ by
\eqref{eq: gradient in cylindrical coordinates}.

We claim that $W\leq\psi$ in $E$ provided $\varepsilon$ is sufficiently
small, depending only on $n$, $p$, and $\beta$. Suppose to the contrary
that
$$
\sup_E(W-\psi)>0,
$$
and choose a maximizing sequence $(\rho_i,z_i)\in E$ for $W-\psi$.
Passing to a subsequence, we may assume that it converges to a point
$(\bar\rho,\bar z)$ in the closure of $E$.

Suppose first that $\bar\rho=0$, allowing $(\bar\rho,\bar z)$ to be
either of the two tips $(0,\pm1)$. Then $W(\rho_i,z_i)\to0$ by
\eqref{eq: W vanishes on the axis} and the continuity of $W$. Since
$\psi>0$, this contradicts the positivity of the supremum. If
$\bar\rho>0$ and $(\bar\rho,\bar z)$ lies on the boundary of $E$, then
$|\bar z|<1$ and $\bar\rho=\varepsilon h(\bar z)$. Consequently,
$\psi(\rho_i,z_i)\to M\geq W(\bar\rho,\bar z)$, again contradicting the
positivity of the supremum. We conclude that $(\bar\rho,\bar z)\in E$.
By continuity, $W-\psi$ attains its positive maximum over $E$ at
$(\bar\rho,\bar z)$, so
$$
W(\bar\rho,\bar z)>\psi(\bar\rho,\bar z)>0.
$$
In particular, $\nabla V(\bar\rho,\bar z)\neq0$. By Lemma
\ref{lem: meridional equations}, $V$ is smooth near $(\bar\rho,\bar z)$,
and both \eqref{eq: equation for V} and \eqref{eq: equation for W} hold
there. In the following calculation, we evaluate all functions at
$(\bar\rho,\bar z)$ and write $\rho$ and $z$ for $\bar\rho$ and $\bar z$,
respectively. At the maximum, the first and second derivative tests give
$$
\nabla W=\nabla\psi\qquad\text{and}\qquad\nabla^{2}W\leq\nabla^{2}\psi
$$
in the sense of symmetric matrices. Since $A_\nu$ is positive definite,
$A_\nu:\nabla^{2}W\leq A_\nu:\nabla^{2}\psi$. We substitute these relations
into \eqref{eq: equation for W} and multiply by $\rho^{2}W^{-1}>0$.
Recalling that the first coordinate of $\nu$ is $\nu_1=W|\nabla V|^{-1}$,
we obtain
\begin{equation}\label{eq: contact inequality}
0\leq A_\nu:T+(n-2)(d_1-1)+2(p-2)\nu_1\bigl(P_\nu S\nu\bigr)\cdot d,
\end{equation}
where
$$
d=(d_1,d_2): =\frac{\rho\nabla\psi}{W},\qquad T: =\frac{\rho^{2}\nabla^{2}\psi}{W},\qquad\text{and}\qquad S: =\frac{\rho\nabla^{2}V}{W}.
$$

To compare the right-hand side of \eqref{eq: contact inequality} with
$F_\beta$, we set
$$
s: =\frac{\psi}{W}\in(0,1),\qquad\tau: =\nu_1^{2}\in(0,1],\qquad\text{and}\qquad\mu: =\frac{\rho h'(z)}{h(z)}.
$$
The quantities $\mu$ and $\rho^{2}/h(z)$ come from the localization and are
small. Since $\rho<\varepsilon h(z)\leq\varepsilon$ and $|h'|\leq2$ on
$[-1,1]$, they satisfy
\begin{equation}\label{eq: small quantities}
|\mu|\leq2\varepsilon\qquad\text{and}\qquad\frac{\rho^{2}}{h(z)}\leq\varepsilon^{2}.
\end{equation}
A direct computation with $h''=-2$ gives
$$
d=(\beta s,\,-\beta s\mu),\qquad T_{11}=-\beta(1-\beta)s,\qquad T_{12}=-\beta^{2}s\mu
$$
and
$$
T_{22}=s\Bigl(\beta(\beta+1)\mu^{2}+\frac{2\beta\rho^{2}}{h(z)}\Bigr).
$$
The entries of $A=A_\nu$ are
$$
A_{11}=1+(p-2)\tau,\qquad A_{12}=(p-2)\nu_1\nu_2,\qquad\text{and}\qquad A_{22}=1+(p-2)(1-\tau).
$$
It remains to determine $S$. Its first row is $(S_{11},S_{12})=(d_1,d_2)$
because $\nabla W=\nabla\psi$, and we find the last entry from equation
\eqref{eq: equation for V}, which takes the form
$$
A_{11}S_{11}+2A_{12}S_{12}+A_{22}S_{22}=-(n-2).
$$
We obtain the leading terms by setting $\mu$ and $\rho^{2}/h(z)$ equal to zero
in these formulas. They are
$$
d^{0}: =(\beta s,0),\qquad T^{0}: =\begin{pmatrix}-\beta(1-\beta)s&0\\0&0\end{pmatrix},\qquad\text{and}\qquad S^{0}: =\begin{pmatrix}\beta s&0\\0&\sigma_0\end{pmatrix},
$$
where $\sigma_0: =-(n-2+A_{11}\beta s)/A_{22}$. Since $S^{0}$ is diagonal, the
first entry of $P_\nu S^{0}\nu$ is $\nu_1(1-\tau)(\beta s-\sigma_0)$, and the
identity $A_{11}+A_{22}=p$ gives
$$
\beta s-\sigma_0=\frac{p\beta s+n-2}{A_{22}}.
$$
If we replace $d$, $T$, and $S$ by $d^{0}$, $T^{0}$, and $S^{0}$, then the
right-hand side of \eqref{eq: contact inequality} becomes
\begin{align*}
&-\beta(1-\beta)s\bigl(1+(p-2)\tau\bigr)+(n-2)(\beta s-1)\\
&\qquad+\frac{2(p-2)\tau(1-\tau)}{1+(p-2)(1-\tau)}\,\beta s(p\beta s+n-2)=F_\beta(s,\tau),
\end{align*}
where $F_\beta$ is defined in \eqref{def: F}.

To estimate the error caused by this replacement, we use $\beta,s\in(0,1)$ and
$\varepsilon\leq\frac{1}{4}$. In view of \eqref{eq: small quantities}, we have
$$
|d_2|\leq2\varepsilon,\qquad|T_{12}|\leq2\varepsilon,\qquad\text{and}\qquad|T_{22}|\leq10\varepsilon^{2}\leq3\varepsilon.
$$
For the matrix $S$, we find
$$
S-S^{0}=\begin{pmatrix}0&d_2\\[2pt] d_2&-\frac{2A_{12}d_2}{A_{22}}\end{pmatrix},
$$
where $|A_{12}|\leq\frac{p-2}{2}$ and $A_{22}\geq1$. We also have
$|\sigma_0|\leq n+p-3$ since $A_{11}\leq p-1$. Thus, each entry of
$d-d^{0}$, $T-T^{0}$, and $S-S^{0}$ is bounded in absolute value by
$C\varepsilon$. Each entry of $A_\nu$, $P_\nu$, $\nu$, $d^{0}$, $T^{0}$,
and $S^{0}$ is bounded in absolute value by $C$. Here, $C$ depends only
on $n$ and $p$. As a polynomial in these entries, the right-hand side of
\eqref{eq: contact inequality} is Lipschitz on bounded sets. Applying
the preceding bounds to \eqref{eq: contact inequality}, we obtain
$$
0\leq F_\beta(s,\tau)+C_1\varepsilon
$$
for some $C_1>0$ depending only on $n$ and $p$. On the other hand, Lemma
\ref{lem: negativity} gives $F_\beta(s,\tau)\leq-\kappa_\beta$. If we choose
$$
\varepsilon: =\min\Bigl\{\frac{1}{4},\frac{\kappa_\beta}{2C_1}\Bigr\},
$$
then these two inequalities contradict each other, and the claim is proved.

Since the function $-v$ is also $p$-harmonic and axially symmetric, and its
transverse derivative is $-W$, the claim can be applied to $-v$ as well. We
thus conclude that $|W|\leq\psi$ in $E$. Taking $z=0$ in this inequality, we
obtain
$$
|\partial_\rho V(\rho,0)|\leq M\Bigl(\frac{\rho}{\varepsilon}\Bigr)^{\beta}\quad\text{for }0<\rho<\varepsilon,
$$
which is precisely \eqref{eq: decay} for $a=0$ and $R=1$.
\end{proof}

The Liouville theorem can now be derived from this decay estimate by letting
the radius tend to infinity.

\begin{proof}[Proof of Theorem \ref{thm: gap} \ref{item: Liouville}]
After a rotation and a translation, we may assume that $u$ is axially
symmetric about the $x_n$-axis. This does not change the equation, and
\eqref{cond: growth} remains true, possibly with a larger constant $C_0$. Let
$U$ denote the meridional profile of $u$. We fix $\beta\in(\sigma,\beta_{*})$
and choose $\varepsilon$ as in Proposition \ref{prop: decay}.

Fix $z_0\in\mathbb{R}$ and $\rho>0$, and set $a=(0,z_0)$. Let
$R>\max\{1+|z_0|,\rho/\varepsilon\}$. To bound $Du$ in $B_{3R/2}(a)$, we apply
Lemma \ref{lem: classical estimate} with $f\equiv0$ in the ball
$B_{R/2}(y)\subset B_{2R}(a)$ for each $y\in B_{3R/2}(a)$. Together with
\eqref{cond: growth}, this gives
$$
\sup_{B_{3R/2}(a)}|Du|\leq\frac{C}{R}\osc_{B_{2R}(a)}u\leq\frac{2CC_0}{R}(1+|z_0|+2R)^{1+\sigma}\leq CC_0R^{\sigma},
$$
where $C$ depends only on $n$ and $p$. Proposition \ref{prop: decay} then yields
$$
|\partial_\rho U(\rho,z_0)|\leq\Bigl(\frac{\rho}{\varepsilon R}\Bigr)^{\beta} CC_0R^{\sigma}=CC_0\Bigl(\frac{\rho}{\varepsilon}\Bigr)^{\beta} R^{\sigma-\beta}.
$$
Letting $R\to\infty$ and using $\sigma<\beta$, we obtain
$\partial_\rho U(\rho,z_0)=0$. Since $z_0\in\mathbb{R}$ and $\rho>0$
were arbitrary, \eqref{eq: gradient in cylindrical coordinates} gives
$D_{x'}u=0$ in $\{x'\neq0\}$ and hence, by continuity, throughout
$\mathbb{R}^{n}$. Thus, $u(x)=g(x_n)$ for some $g\in C^{1}(\mathbb{R})$.

We test the weak equation against $\varphi(x)=\zeta(x')\phi(x_n)$,
where $\phi\in C_c^{\infty}(\mathbb{R})$ and
$\zeta\in C_c^{\infty}(\mathbb{R}^{n-1})$ has integral one. Integrating
first in the transverse variables, we obtain
$$
\int_{\mathbb{R}}|g'(t)|^{p-2}g'(t)\phi'(t)\,dt=0
$$
for every $\phi\in C_c^{\infty}(\mathbb{R})$. Hence, the flux $|g'|^{p-2}g'$ is constant.
Since the flux map is strictly increasing, $g'$ is constant. It follows
that $u$ is affine.
\end{proof}

\section{The inhomogeneous equation}\label{section 4}
The proof of Theorem~\ref{thm: poisson} is an adaptation of the blow-up
argument of Ma, Wang, and Zhu \cite[Proposition 8.1]{MWZ26}. We use the same
blow-up scale and distinguish between bounded and unbounded sequences of
normalized gradients at the base points. If these gradients are bounded, the
main difficulty is that the axis of symmetry may move under rescaling. We
track its position to determine the structure of the limiting $p$-harmonic
function. If the gradients are unbounded, we linearize the equation, and no
symmetry assumption is needed.

As in Section~\ref{section 2}, we write $\alpha=1/(p-1)$ throughout this
section.

\begin{proof}[Proof of Theorem \ref{thm: poisson}]
We first reduce the theorem to an estimate on the unit ball. We claim that
there is a constant $C_{*}>0$, depending only on $n$ and $p$, such that
\begin{equation}\label{eq: unit scale estimate}
[Du]_{C^{0,\alpha}(B_{1/2})}\leq C_{*}\Bigl(\|u\|_{L^{\infty}(B_1)}+\|f\|_{L^{\infty}(B_1)}^{\alpha}\Bigr)
\end{equation}
for every $f\in L^{\infty}(B_1)$ and every axially symmetric weak solution
$u\in W^{1,p}(B_1)$ of $-\Delta_pu=f$ in $B_1$.

To deduce the theorem from this claim, let $u$, $f$, $\ell$, and
$B_{2R}(x_0)\subset\subset\Omega$ be as in Theorem \ref{thm: poisson}. The
rescaled functions
$$
\widetilde{u}(x): =u(x_0+2Rx)-\inf_{B_{2R}(x_0)}u\qquad\text{and}\qquad\widetilde{f}(x): =(2R)^{p}f(x_0+2Rx),\quad x\in B_1,
$$
satisfy
$$
-\Delta_p\widetilde{u}=\widetilde{f}\qquad\text{and}\qquad 0\leq\widetilde{u}\leq\osc_{B_{2R}(x_0)}u<\infty\quad\text{in }B_1.
$$
Moreover, $\widetilde{u}$ is axially
symmetric about the line $\{(2R)^{-1}(y-x_0) \;:\; y\in\ell\}$.
Since $D\widetilde{u}(x)=2R\,Du(x_0+2Rx)$ and $p\alpha=1+\alpha=p'$,
we apply \eqref{eq: unit scale estimate} to $\widetilde{u}$ to obtain
$$
(2R)^{p'}[Du]_{C^{0,\alpha}(B_R(x_0))}\leq C_{*}\Bigl(\osc_{B_{2R}(x_0)}u+(2R)^{p'}\|f\|_{L^{\infty}(B_{2R}(x_0))}^{\alpha}\Bigr),
$$
giving \eqref{eq: main estimate} with $C=C_{*}$.

To show that $u\in C^{1,\alpha}_{\loc}(\Omega)$, fix a ball
$B\subset\subset\Omega$. Choose $R>0$ so small that the open neighborhood
$B'$ of $B$ with radius $2R$ is compactly contained in $\Omega$.
For $x,y\in B$ satisfying $|x-y|<R$, we apply \eqref{eq: main estimate}
in $B_R(x)$ to bound $|Du(x)-Du(y)|$ by a constant multiple of
$|x-y|^{\alpha}$. The constant depends only on the structural parameters,
$R$, the oscillation of $u$ in $B'$, and the norm of $f$ in
$L^{\infty}(B')$. For $|x-y|\geq R$, we use the boundedness of $Du$
in $B$. Hence, $[Du]_{C^{0,\alpha}(B)}<\infty$.

We now prove the claim by contradiction. Estimate
\eqref{eq: unit scale estimate} is immediate if
$$
\lambda: =\|u\|_{L^{\infty}(B_1)}+\|f\|_{L^{\infty}(B_1)}^{\alpha}
$$
is zero or infinite. Otherwise, we can replace $u$ and $f$ by
$\lambda^{-1}u$ and $\lambda^{1-p}f$, respectively, without changing
the estimate.
Hence, if the claim fails, we can choose functions $f_j\in L^{\infty}(B_1)$,
weak solutions $u_j\in W^{1,p}(B_1)$ of $-\Delta_pu_j=f_j$ in $B_1$,
and lines $\ell_j$ such that $u_j$ is axially symmetric about $\ell_j$ and
\begin{equation}\label{eq: contradiction sequence}
\|u_j\|_{L^{\infty}(B_1)}+\|f_j\|_{L^{\infty}(B_1)}^{\alpha}\leq1\qquad\text{and}\qquad[Du_j]_{C^{0,\alpha}(B_{1/2})}\to\infty.
\end{equation}
For each $j$, we may rotate the coordinates about the origin so that
$\ell_j=\{(\bar{c}_j,t) \;:\; t\in\mathbb{R}\}$ for some
$\bar{c}_j\in\mathbb{R}^{n-1}$. We apply Lemma \ref{lem: classical estimate}
on $B_{1/4}(y)$ for each $y\in B_{3/4}$. Together with
\eqref{eq: contradiction sequence}, this gives a constant $C_2>0$
depending only on $n$ and $p$ such that
\begin{equation}\label{eq: uniform gradient bound}
\sup_{B_{3/4}}|Du_j|\leq C_2\quad\text{for every }j.
\end{equation}

By \eqref{eq: contradiction sequence}, we can choose points
$x_j,y_j\in B_{1/2}$ satisfying $x_j\neq y_j$ and
$$
\frac{|Du_j(x_j)-Du_j(y_j)|}{|x_j-y_j|^{\alpha}}\to\infty.
$$
Then $\delta_j: =|x_j-y_j|\to0$ by \eqref{eq: uniform gradient bound}.
Discarding finitely many terms, we may assume that
$\delta_j\leq\frac{1}{8}$ and $Du_j(x_j)\neq Du_j(y_j)$ for every $j$.
For $0\leq r\leq\frac{1}{8}$, set
$$
E_j(r): =\max_{\overline{B_r(x_j)}}|Du_j-Du_j(x_j)|.
$$
The function $E_j$ is continuous and bounded by $2C_2$ since
$\overline{B_{1/8}(x_j)}\subset B_{3/4}$. We can therefore choose
$r_j\in[\delta_j,\frac{1}{8}]$ such that
$$
\frac{E_j(r_j)}{r_j^{\alpha}}=\max_{\delta_j\leq r\leq\frac{1}{8}}\frac{E_j(r)}{r^{\alpha}}= :M_j,
$$
and set $\mu_j: =E_j(r_j)=M_jr_j^{\alpha}$. Then
$$
M_j\geq\frac{E_j(\delta_j)}{\delta_j^{\alpha}}\to\infty,\qquad0<\mu_j\leq2C_2,\qquad\text{and}\qquad r_j^{\alpha}=\frac{\mu_j}{M_j}\to0.
$$
For $x\in B_{1/(2r_j)}$, define
$$
h_j(x): =\frac{u_j(x_j+r_jx)-u_j(x_j)}{r_j\mu_j}\qquad\text{and}\qquad w_j(x): =h_j(x)-q_j\cdot x,
$$
where $q_j: =\mu_j^{-1}Du_j(x_j)\in\mathbb{R}^{n}$. Since
$$
Dw_j(x)=\frac{Du_j(x_j+r_jx)-Du_j(x_j)}{\mu_j},
$$
our choice of $r_j$ gives
\begin{equation}\label{eq: normalization}
\begin{aligned}
&w_j(0)=0,\qquad Dw_j(0)=0,\qquad\max_{\overline{B_1}}|Dw_j|=1,\\
&\sup_{B_L}|Dw_j|\leq L^{\alpha}\quad\text{for }1\leq L\leq\frac{1}{8r_j}.
\end{aligned}
\end{equation}
Consequently, $|w_j|\leq L^{1+\alpha}$ in $B_L$ for the same range of $L$.
By rescaling, $h_j$ is a weak solution of
\begin{equation}\label{eq: rescaled equation}
-\Delta_ph_j=-\div\mathcal{A}(q_j+Dw_j)=g_j\quad\text{in }B_{1/(2r_j)},
\end{equation}
where
$$
g_j(x): =\frac{r_j}{\mu_j^{p-1}}f_j(x_j+r_jx).
$$
Since $\alpha(p-1)=1$, we have $r_j\mu_j^{1-p}=M_j^{1-p}$, so
\begin{equation}\label{eq: forcing vanishes}
\|g_j\|_{L^{\infty}(B_{1/(2r_j)})}\leq M_j^{1-p}\to0.
\end{equation}
After passing to a subsequence, we may assume that either $q_j$ converges
or $|q_j|\to\infty$. Both alternatives contradict \eqref{eq: normalization}.

\smallskip
\noindent\textit{Case 1. Bounded normalized gradients.}
Suppose that $q_j\to q$ for some $q\in\mathbb{R}^{n}$. From
\eqref{eq: normalization} and the convergence of $q_j$, we see that
for each $L\geq1$, the functions $h_j$ are bounded on $B_{2L}$ uniformly
in $j$ once $j$ is sufficiently large. In view of \eqref{eq: forcing vanishes},
we can apply Lemma \ref{lem: classical estimate} on $B_1(y)$ for each
$y\in B_L$ to bound $Dh_j$ in $C^{0,\eta}(B_L)$ uniformly in $j$.
By the Arzel\`a--Ascoli theorem and a diagonal argument, a subsequence
of $h_j$ converges in $C^{1}_{\loc}(\mathbb{R}^{n})$ to a function $h$.
Passing to the limit in the weak formulation of
\eqref{eq: rescaled equation} and using \eqref{eq: forcing vanishes},
we see that $h$ is $p$-harmonic in $\mathbb{R}^{n}$. Since
$|h_j(x)|\leq|w_j(x)|+|q_j||x|$, we deduce from \eqref{eq: normalization}
that
\begin{equation}\label{eq: growth of the limit}
|h(x)|\leq(1+|q|)(1+|x|)^{1+\alpha}\quad\text{for every }x\in\mathbb{R}^{n}.
\end{equation}
At this stage, the argument in \cite[Proposition 8.1]{MWZ26} assumes
that every entire $p$-harmonic function of growth $O(|x|^{p'})$ is affine.
Our Liouville theorem in Section~\ref{section 3} requires axial symmetry.
We therefore determine what symmetry the limit inherits from $h_j$ as the
axes move under rescaling.

The distance from $x_j+r_jx$ to $\ell_j$ equals $r_j|x'+c_j|$, where
$$
c_j: =\frac{x_j'-\bar{c}_j}{r_j}\in\mathbb{R}^{n-1},
$$
so $h_j$ is axially symmetric about the line
$\{(-c_j,t) \;:\; t\in\mathbb{R}\}$. Thus, $h_j$ is constant along
every circular arc in $B_{1/(2r_j)}$ lying in a hyperplane $\{x_n=t\}$
and centered at $(-c_j,t)$. Differentiating along these arcs, we obtain
\begin{equation}\label{eq: tangential derivative}
D_{x'}h_j(x)\cdot\omega=0
\end{equation}
for every $x\in B_{1/(2r_j)}$ satisfying $x'+c_j\neq0$ and every
$\omega\in\mathbb{R}^{n-1}$ satisfying $\omega\cdot(x'+c_j)=0$.
Passing to a further subsequence, we may assume that either $c_j$
converges or $|c_j|\to\infty$.

\smallskip
\noindent\textit{Case 1a. The axes remain at a bounded distance from the origin.}
Suppose that $c_j\to c$ for some $c\in\mathbb{R}^{n-1}$. Fix
$x\in\mathbb{R}^{n}$ satisfying $x'+c\neq0$ and choose
$\omega\in\mathbb{R}^{n-1}$ satisfying $\omega\cdot(x'+c)=0$.
For all sufficiently large $j$, we have $x\in B_{1/(2r_j)}$ and
$x'+c_j\neq0$. The vectors
$$
\omega_j: =\omega-\frac{\omega\cdot(x'+c_j)}{|x'+c_j|^{2}}(x'+c_j)
$$
converge to $\omega$ and satisfy $\omega_j\cdot(x'+c_j)=0$. Hence,
by \eqref{eq: tangential derivative} and the convergence of $h_j$ in
$C^{1}_{\loc}(\mathbb{R}^{n})$, we obtain $D_{x'}h(x)\cdot\omega=0$.
For each $\rho>0$ and $t\in\mathbb{R}$, the tangential gradient of $h$
therefore vanishes on the sphere $\{(y',t) \;:\; |y'+c|=\rho\}$.
Since $n-1\geq2$, each such sphere is connected. Consequently, $h$ is
constant on each sphere, so $h$ is axially symmetric about the line
$\{(-c,t) \;:\; t\in\mathbb{R}\}$. Since $\alpha<\beta_{*}$ by
Theorem \ref{thm: gap} \ref{item: gap}, the growth bound
\eqref{eq: growth of the limit} allows us to apply
Theorem \ref{thm: gap} \ref{item: Liouville} to conclude that $h$ is affine.

\smallskip
\noindent\textit{Case 1b. The axes escape to infinity.}
Suppose that $|c_j|\to\infty$. Passing to a subsequence, we may assume
that $c_j/|c_j|\to\vartheta$ for some unit vector
$\vartheta\in\mathbb{R}^{n-1}$. Fix $x\in\mathbb{R}^{n}$ and choose
$\omega\in\mathbb{R}^{n-1}$ satisfying $\omega\cdot\vartheta=0$.
Define $\omega_j$ as in Case 1a for all sufficiently large $j$.
Since $(x'+c_j)/|x'+c_j|\to\vartheta$, we again have
$\omega_j\to\omega$. Passing to the limit in
\eqref{eq: tangential derivative}, we obtain $D_{x'}h(x)\cdot\omega=0$.
Consequently,
$$
h(x',x_n)=H(\vartheta\cdot x',x_n)\quad\text{for }x\in\mathbb{R}^{n},\qquad\text{where}\qquad H(y_1,y_2): =h(y_1\vartheta,y_2).
$$
We test the equation for $h$ against functions of the form
$\phi(\vartheta\cdot x',x_n)\zeta(x'')$, where $x''\in\mathbb{R}^{n-2}$
denotes the coordinates of the projection of $x'$ onto the orthogonal
complement of $\vartheta$. Take an arbitrary
$\phi\in C_c^{\infty}(\mathbb{R}^{2})$ and choose
$\zeta\in C_c^{\infty}(\mathbb{R}^{n-2})$ with integral one.
Integrating over this orthogonal complement, we find that $H$ is
$p$-harmonic in $\mathbb{R}^{2}$.

Proposition 2 in the amended version of \cite{ATU17} relies on
\cite{BK05} and gives constants $\gamma\in(\alpha,1)$ and $C>0$
depending only on $p$ such that
$$
[\nabla\widetilde{H}]_{C^{0,\gamma}(D_{1/2})}\leq C\|\widetilde{H}\|_{L^{\infty}(D_1)}
$$
for every $\widetilde{H}\in C^{1}(\overline{D_1})$ solving the homogeneous $p$-Laplace
equation in the planar disk $D_1$.
Applying this estimate to $\widetilde{H}(y): =H(Ly)-H(0)$ for $L\geq1$
and using \eqref{eq: growth of the limit}, we obtain
$$
[\nabla H]_{C^{0,\gamma}(D_{L/2})}=L^{-1-\gamma}[\nabla\widetilde{H}]_{C^{0,\gamma}(D_{1/2})}\leq CL^{-1-\gamma}(1+L)^{1+\alpha}
$$
where $C$ is independent of $L$. The right-hand side tends to zero as
$L\to\infty$ since $\gamma>\alpha$. Hence, $\nabla H$ is constant, and
$h$ is again affine.

In both cases, $w(x): =h(x)-q\cdot x$ is affine. Since $w_j\to w$ in
$C^{1}_{\loc}(\mathbb{R}^{n})$, we deduce from \eqref{eq: normalization} that
$$
Dw(0)=0\qquad\text{and}\qquad \max_{\overline{B_1}}|Dw|=1,
$$
a contradiction.

\smallskip
\noindent\textit{Case 2. Unbounded normalized gradients.}
Suppose that $|q_j|\to\infty$. After passing to a subsequence, we have
$q_j/|q_j|\to\bar{q}$ for some unit vector $\bar{q}\in\mathbb{R}^{n}$. Set
$$
\mathcal{A}_j(\xi): =\frac{\mathcal{A}(q_j+\xi)-\mathcal{A}(q_j)}{|q_j|^{p-2}}\qquad\text{and}\qquad b_j: =\frac{g_j}{|q_j|^{p-2}}.
$$
By \eqref{eq: rescaled equation} and \eqref{eq: forcing vanishes},
$w_j$ is a weak solution of $-\div\mathcal{A}_j(Dw_j)=b_j$ in
$B_{1/(2r_j)}$, and $\|b_j\|_{L^{\infty}}\to0$. Define the unit vectors
$\nu_j(\xi): =(q_j+\xi)/|q_j+\xi|$ for $|\xi|<|q_j|$. By
\eqref{eq: derivative of A},
\begin{equation}\label{eq: convergence of the linearization}
D\mathcal{A}_j(\xi)=\Bigl(\frac{|q_j+\xi|}{|q_j|}\Bigr)^{p-2}A_{\nu_j(\xi)}\to A_{\bar{q}}
\end{equation}
uniformly for $\xi$ in bounded subsets of $\mathbb{R}^{n}$.

Fix $K\geq1$ and set $R_1: =(4K)^{\alpha}$. For all sufficiently large
$j$, we have $4K\leq\frac{1}{8r_j}$, $|q_j|\geq2R_1$, and
$\|b_j\|_{L^{\infty}}\leq1$. Then $|Dw_j|\leq R_1$ in $B_{4K}$
by \eqref{eq: normalization}. Since
$\frac{1}{2}\leq|q_j+\xi|/|q_j|\leq\frac{3}{2}$ for $|\xi|\leq R_1$, we deduce
from \eqref{eq: ellipticity} and \eqref{eq: convergence of the linearization}
that
\begin{equation}\label{eq: uniform ellipticity}
2^{2-p}|\zeta|^{2}\leq D\mathcal{A}_j(\xi)\zeta\cdot\zeta\leq(p-1)\Bigl(\frac{3}{2}\Bigr)^{p-2}|\zeta|^{2}
\end{equation}
for all $\xi,\zeta\in\mathbb{R}^{n}$ satisfying $|\xi|\leq R_1$.

To bound $Dw_j$ in a H\"older space, we consider difference quotients. Fix
$i\in\{1,\dots,n\}$ and $0<|t|<K$, and set
$$
w_{j,t}(x): =\frac{w_j(x+te_i)-w_j(x)}{t},\quad x\in B_{3K}.
$$
The difference quotient of $b_j$ is a derivative, namely
\[
 \frac{b_j(\,\cdot+te_i)-b_j}{t}
 =\partial_i\int_0^{1} b_j(\,\cdot+\theta te_i)\,d\theta
 \quad\text{in }\mathcal D'(B_{3K}).
\]
We verify this identity by translating the test function and integrating in
$\theta$. If we take the difference quotient in the weak formulation of the
equation for $w_j$, we therefore obtain
$$
\int_{B_{3K}}\bigl(N_{j,t}Dw_{j,t}+F_{j,t}\bigr)\cdot D\varphi\,dx=0
$$
for every $\varphi\in C_c^{\infty}(B_{3K})$, where
\begin{align*}
N_{j,t}(x)&: =\int_0^{1}D\mathcal{A}_j\bigl(Dw_j(x)+\theta(Dw_j(x+te_i)-Dw_j(x))\bigr)\,d\theta,\\
F_{j,t}(x)&: =e_i\int_0^{1}b_j(x+\theta te_i)\,d\theta.
\end{align*}
By \eqref{eq: uniform ellipticity}, the symmetric matrices $N_{j,t}$ are
uniformly elliptic with constants depending only on $p$. We also have
$|F_{j,t}|\leq1$ and $|w_{j,t}|\leq R_1$ in $B_{3K}$. Hence, we can apply the
interior H\"older estimate for linear equations in divergence form with bounded
measurable coefficients \cite[Theorem 8.24]{GT01}. It gives constants
$\eta_1\in(0,1)$ and $C>0$, depending only on $n$, $p$, and $K$, such that
$[w_{j,t}]_{C^{0,\eta_1}(B_{2K})}\leq C$. We let $t\to0$ and see that
$\partial_iw_j$ satisfies the same bound for every $i\in\{1,\dots,n\}$ and all
sufficiently large $j$.

Since $K\geq1$ is arbitrary, the Arzel\`a--Ascoli theorem and a diagonal
argument give a subsequence of $w_j$ that converges in
$C^{1}_{\loc}(\mathbb{R}^{n})$ to a function $w$. To find the equation for $w$,
we use \eqref{eq: convergence of the linearization} and $\mathcal{A}_j(0)=0$,
which give $\mathcal{A}_j(\xi)\to A_{\bar{q}}\xi$ uniformly for $\xi$ in bounded
sets. We can therefore pass to the limit in the weak formulation, and we see
that $\div(A_{\bar{q}}Dw)=0$ holds weakly in $\mathbb{R}^{n}$.

Since $A_{\bar{q}}$ is constant, symmetric, and positive definite,
the function $\widetilde{w}(y): =w(A_{\bar{q}}^{1/2}y)$ is weakly
harmonic. By Weyl's lemma, it is harmonic in $\mathbb{R}^{n}$.
Moreover, \eqref{eq: normalization} gives
$|\widetilde{w}(y)|\leq C(1+|y|)^{1+\alpha}$. The interior derivative
estimates for harmonic functions \cite[Theorem 2.10]{GT01} give,
for every $y_0\in\mathbb{R}^{n}$ and $L\geq1$,
$$
|D^{2}\widetilde{w}(y_0)|\leq\frac{C}{L^{2}}\sup_{B_L(y_0)}|\widetilde{w}|\leq\frac{C}{L^{2}}(1+|y_0|+L)^{1+\alpha},
$$
where the right-hand side tends to zero as $L\to\infty$ since $\alpha<1$.
Hence, $\widetilde{w}$ is affine, and so is $w$. As in the first case, this
is incompatible with the conditions
$$
Dw(0)=0\qquad\text{and}\qquad \max_{\overline{B_1}}|Dw|=1
$$
resulting from \eqref{eq: normalization}.

This proves the claim, and the proof of Theorem \ref{thm: poisson} is
complete.
\end{proof}

\section{The sharp growth order and regularity at the axis}\label{section 5}
This section is devoted to the proof of Theorem \ref{thm: sharp}. The barrier
argument of Section \ref{section 3} yields decay only for exponents smaller
than $\beta_{*}$, whereas $\beta_{*}<k_n(p)-1$ according to Lemma
\ref{lem: degree}. For this reason, we consider, in place of the transverse
derivative $W$, a function $Z=\mathcal{G}(\nabla V)$ of the gradient of the
profile. The function $\mathcal{G}$ is chosen in such a way that $Z$ is a
power of $\rho$ when $V$ is the profile of $-u_0$, where $u_0$ denotes the
homogeneous solution in \eqref{eq: KS function}. The main difficulty is that
the contact inequality then becomes an identity at the critical exponent
$k_n(p)-1$. To obtain decay at this exponent, we first estimate the gap
between the two sides for smaller exponents, and then we construct a barrier
whose logarithmic slope varies. Throughout this section, we write
$$
k: =k_n(p),\qquad\bar\beta: =k-1,\qquad\text{and}\qquad\mathbb{R}^{2}_{+}: =\bigl\{\xi=(\xi_1,\xi_2)\in\mathbb{R}^{2} \;:\; \xi_1>0\bigr\},
$$
and for each unit vector $\nu=(\nu_1,\nu_2)\in\mathbb{R}^{2}$, we set $\nu^{\perp}: =(-\nu_2,\nu_1)$.

We first express $u_0$ in polar coordinates. Let $f$ denote the angular factor in
\eqref{eq: KS function}. By \cite[Theorem 1.1]{KS26}, we have $f(\pi-\theta)=f(\theta)$
for $\theta\in[0,\pi]$. Since $Du_0\neq0$ in $\mathbb{R}^{n}\setminus\{0\}$, Lemma
\ref{lem: smoothness} implies that $u_0$ is smooth there. In particular, $f$ is smooth.
Let $V_0$ denote the meridional profile of $-u_0$, so that
$$
V_0(r\sin\theta,r\cos\theta)=-r^{k}f(\theta)\quad\text{for }r>0\text{ and }\theta\in[0,\pi].
$$
The profile $V_0$ is smooth in $\mathbb{R}^{2}\setminus\{0\}$, even in $z$, and
homogeneous of degree $k$. The construction in \cite{KS26} uses the representation
\begin{equation}\label{eq: phase}
f=q\cos(\theta+\phi)\qquad\text{and}\qquad f'=-kq\sin(\theta+\phi)\qquad\text{on }\Bigl[0,\frac{\pi}{2}\Bigr]
\end{equation}
for a positive function $q$ and a continuous function $\phi$ satisfying
\begin{equation}\label{eq: quarter turn}
\phi(0)=0\qquad\text{and}\qquad\phi\Bigl(\frac{\pi}{2}\Bigr)=\frac{\pi}{2}.
\end{equation}
Following \cite{KS26}, we call $\theta+\phi$ the phase. The identities in
\eqref{eq: phase} are those in \cite[(2.3)]{KS26}, and
\eqref{eq: quarter turn} means that the phase vanishes at $\theta=0$ and
equals $\pi$ at $\theta=\frac{\pi}{2}$. This is the endpoint condition in
\cite[(3.1)]{KS26} that determines $k$. Both $q$ and $\phi$ are smooth on
$[0,\frac{\pi}{2}]$. For $q$, this follows from the smoothness of $f$ and the
identity $q^{2}=f^{2}+k^{-2}(f')^{2}$, because $q$ is positive. The
smoothness of $\phi$ follows from its continuity and from the fact that
$\cos(\theta+\phi)$ and $\sin(\theta+\phi)$ are smooth by \eqref{eq: phase}.

Let us compute the gradient of $V_0$. From the polar representation, we get
$\partial_rV_0=-kr^{\bar\beta}f$ and
$r^{-1}\partial_\theta V_0=-r^{\bar\beta}f'$, while the unit vectors in the
directions of increasing $r$ and $\theta$ are given by
$(\sin\theta,\cos\theta)$ and $(\cos\theta,-\sin\theta)$, respectively.
Inserting \eqref{eq: phase}, we find that, for $r>0$ and
$\theta\in[0,\frac{\pi}{2}]$,
\begin{equation}\label{eq: polar gradient}
\nabla V_0(r\sin\theta,r\cos\theta)=kr^{\bar\beta}q(\theta)\bigl(\sin\phi(\theta),-\cos\phi(\theta)\bigr).
\end{equation}
This means that $\nabla V_0$ turns by the angle $\phi(\theta)$ when the radial
direction moves from the positive $z$-axis to the ray at polar angle
$\theta$. By \eqref{eq: quarter turn}, the gradient makes a quarter turn from
the axis to the equator, and the next lemma shows that this rotation is
strictly monotone.

\begin{lemma}\label{lem: phase}
For $\theta\in(0,\frac{\pi}{2}]$, we have
\begin{equation}\label{eq: phase equations}
\phi'=\frac{\Theta_1}{\Theta_0\sin\theta}\qquad\text{and}\qquad\frac{q'}{q}=\bar\beta\cot\theta-\frac{\Theta_2}{\Theta_0\sin\theta},
\end{equation}
where
\begin{align*}
\Theta_0&: =\cos^{2}(\theta+\phi)+(p-1)\sin^{2}(\theta+\phi),\\
\Theta_1&: =(p-1)\bar\beta\sin\theta-(n-2)\cos(\theta+\phi)\sin\phi,\\
\Theta_2&: =\bar\beta\cos\theta+\bigl((p-2)\bar\beta+n-2\bigr)\sin(\theta+\phi)\sin\phi.
\end{align*}
Moreover, $\phi'>0$ on $[0,\frac{\pi}{2}]$, and $0<\theta+\phi<\pi$ for $\theta\in(0,\frac{\pi}{2})$.
\end{lemma}
\begin{proof}
We first derive \eqref{eq: phase equations} in our notation. The phase and amplitude
equations can be found in \cite[(2.4) and (2.5)]{KS26}. Fix
$\theta\in(0,\frac{\pi}{2}]$ and set $\nu: =(\sin\phi,-\cos\phi)$,
$e_r: =(\sin\theta,\cos\theta)$, and $e_\theta: =(\cos\theta,-\sin\theta)$, so that
$\nu^{\perp}=(\cos\phi,\sin\phi)$. We differentiate \eqref{eq: polar gradient} with respect
to $r$ and $\theta$ and set $r=1$. This gives
$$
\nabla^{2}V_0\,e_r=\bar\beta kq\,\nu\qquad\text{and}\qquad\nabla^{2}V_0\,e_\theta=kq\Bigl(\frac{q'}{q}\nu+\phi'\nu^{\perp}\Bigr)
$$
at the point $(\sin\theta,\cos\theta)$. The vectors satisfy
$$
e_r\cdot\nu=-\cos(\theta+\phi),\quad e_r\cdot\nu^{\perp}=e_\theta\cdot\nu=\sin(\theta+\phi),
\quad\text{and}\quad e_\theta\cdot\nu^{\perp}=\cos(\theta+\phi),
$$
and since $\nabla^{2}V_0$ is symmetric, we obtain the first relation
$$
\phi'\sin(\theta+\phi)-\frac{q'}{q}\cos(\theta+\phi)=\bar\beta\sin(\theta+\phi).
$$
For the second relation, we apply \eqref{eq: equation for V} to $V_0$. We have
$$
A_\nu:\nabla^{2}V_0=\nabla^{2}V_0e_r\cdot e_r+\nabla^{2}V_0e_\theta\cdot e_\theta+(p-2)\nabla^{2}V_0\nu\cdot\nu,
$$
where
$$
\nu=-\cos(\theta+\phi)e_r+\sin(\theta+\phi)e_\theta.
$$
Moreover, by \eqref{eq: polar gradient}, we have at the same point
$$
\frac{1}{\rho}\,\partial_\rho V_0=\frac{kq\sin\phi}{\sin\theta}.
$$
Dividing by $kq$, we can therefore rewrite equation \eqref{eq: equation for V}
as
$$
\phi'\cos(\theta+\phi)+(p-1)\frac{q'}{q}\sin(\theta+\phi)=(p-1)\bar\beta\cos(\theta+\phi)-(n-2)\frac{\sin\phi}{\sin\theta}.
$$
The two relations thus obtained constitute a linear system for $\phi'$ and
$\frac{q'}{q}$ with determinant $\Theta_0\geq1$. Solving this system and using
the identity
$$
\cos\theta\sin(\theta+\phi)-\sin\phi=\sin\theta\cos(\theta+\phi)
$$
to simplify the formula for $\frac{q'}{q}$, we arrive at
\eqref{eq: phase equations}.

To prove monotonicity, we first determine $\phi'(0)$. We let $\theta\to0$ in the first
equation of \eqref{eq: phase equations} and use $\phi(0)=0$ to obtain
$\phi'(0)=(p-1)\bar\beta-(n-2)\phi'(0)$, that is,
$$
\phi'(0)=\frac{(p-1)\bar\beta}{n-1}>0.
$$
We next show that $\theta+\phi<\pi$ in $(0,\frac{\pi}{2})$. If $\theta+\phi=\pi$ at some
point of $(0,\frac{\pi}{2}]$, then $\sin\phi=\sin\theta$ there, and hence
$\Theta_1=((p-1)\bar\beta+n-2)\sin\theta>0$. The function $\theta+\phi-\pi$ therefore has a
positive derivative at each of its zeros in $(0,\frac{\pi}{2}]$, so it has at most one zero
in this interval. By \eqref{eq: quarter turn}, this zero is $\frac{\pi}{2}$. Since
$\phi(0)=0$, the function is negative in $(0,\frac{\pi}{2})$, as asserted.

Now suppose that $\Theta_1$ vanishes in $(0,\frac{\pi}{2}]$. Let $\theta_1$ be its first
zero in this interval. Since $\phi'(0)>0$ ensures positivity near the origin,
this first zero is well defined. Moreover, $\theta_1<\frac{\pi}{2}$ since
$\Theta_1(\frac{\pi}{2})=(p-1)\bar\beta+n-2$ by \eqref{eq: quarter turn}. Since $\phi'>0$
on $[0,\theta_1)$, we have $0<\phi(\theta_1)<\theta_1+\phi(\theta_1)<\pi$. Using
$\phi'(\theta_1)=0$, we obtain
$$
\Theta_1'(\theta_1)=(p-1)\bar\beta\cos\theta_1+(n-2)\sin\bigl(\theta_1+\phi(\theta_1)\bigr)\sin\phi(\theta_1)>0.
$$
Since $\Theta_1>0$ in $(0,\theta_1)$ and $\Theta_1(\theta_1)=0$, this is impossible.
Hence, $\Theta_1>0$ in $(0,\frac{\pi}{2}]$, and $\phi'>0$ on $[0,\frac{\pi}{2}]$ by
\eqref{eq: phase equations}. In particular, $\phi>0$ in $(0,\frac{\pi}{2}]$, so
$\theta+\phi>0$.
\end{proof}

Consequently, $\phi$ is an increasing bijection of $[0,\frac{\pi}{2}]$ onto itself.
Moreover, $\Theta_1>0$ in $(0,\frac{\pi}{2}]$ and $\Theta_2>0$ in $[0,\frac{\pi}{2})$. We
can now define $\mathcal{G}$ by expressing $\rho^{\bar\beta}$ as a function of the
gradient of $V_0$.

\begin{lemma}\label{lem: hodograph}
The gradient map $\nabla V_0$ is a smooth diffeomorphism of $\mathbb{R}^{2}_{+}$ onto
$\mathbb{R}^{2}_{+}$. The function $\mathcal{G}:\mathbb{R}^{2}_{+}\to(0,\infty)$ defined by
\begin{equation}\label{eq: hodograph}
\mathcal{G}\bigl(\nabla V_0(\rho,z)\bigr)=\rho^{\bar\beta}\quad\text{for }(\rho,z)\in\mathbb{R}^{2}_{+}
\end{equation}
is smooth, positively homogeneous of degree one, and even in $\xi_2$. Moreover,
\begin{equation}\label{eq: profile of G}
\mathcal{G}(\xi)=|\xi|\,\Gamma\Bigl(\frac{\xi_1^{2}}{|\xi|^{2}}\Bigr)\quad\text{for }\xi\in\mathbb{R}^{2}_{+},
\end{equation}
where $\Gamma:(0,1]\to(0,\infty)$ is the continuous function determined by
\begin{equation}\label{eq: Gamma}
\Gamma\bigl(\sin^{2}\phi(\theta)\bigr)=\frac{\sin^{\bar\beta}\theta}{kq(\theta)}\quad\text{for }\theta\in\Bigl(0,\frac{\pi}{2}\Bigr].
\end{equation}
The function $\Gamma$ is bounded and smooth in $(0,1)$, and $\Gamma(\tau)\to0$ as $\tau\to0$.
\end{lemma}
\begin{proof}
We extend $q$ and $\phi$ to $[0,\pi]$ by setting $q(\pi-\theta): =q(\theta)$ and
$\phi(\pi-\theta): =\pi-\phi(\theta)$. Since $V_0$ is even in $z$, the identity
\eqref{eq: polar gradient} holds for every $\theta\in[0,\pi]$. The extensions are smooth
in $(0,\pi)$ because $V_0$ is smooth and has no critical points in
$\mathbb{R}^{2}\setminus\{0\}$. Lemma \ref{lem: phase} gives $\phi'>0$ on $[0,\pi]$, and
thus $\phi$ is a diffeomorphism of $(0,\pi)$ onto itself.

We write the gradient map in polar coordinates. In the domain
$\mathbb{R}^{2}_{+}$, we use the coordinates
$(r,\theta)\in(0,\infty)\times(0,\pi)$ introduced above, while in the target
the polar angle is measured from $(0,-1)$. With respect to these coordinates,
the map $\nabla V_0$ has the form
$$
(r,\theta)\mapsto\bigl(kr^{\bar\beta}q(\theta),\phi(\theta)\bigr)
$$
by \eqref{eq: polar gradient}. Its inverse is obtained by solving first for
the angle and then for the radius, and it is smooth. Consequently, this map is
a diffeomorphism of $(0,\infty)\times(0,\pi)$ onto itself, which proves the
first assertion. It also follows that $\mathcal{G}$ is well defined, positive,
and smooth.

In order to verify the homogeneity of $\mathcal{G}$, we replace $(\rho,z)$ by
$(t\rho,tz)$ in \eqref{eq: hodograph}. As $\nabla V_0$ is homogeneous of
degree $\bar\beta$, this yields
$\mathcal{G}(t^{\bar\beta}\xi)=t^{\bar\beta}\mathcal{G}(\xi)$ for $t>0$ and
$\xi\in\mathbb{R}^{2}_{+}$, that is, $\mathcal{G}$ is positively homogeneous
of degree one. Moreover, $\mathcal{G}$ is even in $\xi_2$, since $V_0$ is even
in $z$. The values of $\mathcal{G}$ on unit vectors are found by setting $r=1$
in \eqref{eq: polar gradient} and \eqref{eq: hodograph}. Taking the
homogeneity into account, we obtain
$$
\mathcal{G}\bigl(\sin\phi(\theta),-\cos\phi(\theta)\bigr)=\frac{\sin^{\bar\beta}\theta}{kq(\theta)}\quad\text{for }\theta\in\Bigl(0,\frac{\pi}{2}\Bigr].
$$
When $\theta$ varies over $(0,\frac{\pi}{2}]$, the argument of $\mathcal{G}$
on the left-hand side passes exactly once through every unit vector in
$\mathbb{R}^{2}_{+}$ with nonpositive second coordinate. Hence,
\eqref{eq: profile of G} holds for the function $\Gamma$ defined by
\eqref{eq: Gamma} when $\xi_2\leq0$. By evenness, the formula extends to every
$\xi\in\mathbb{R}^{2}_{+}$. The map $\theta\mapsto\sin^{2}\phi(\theta)$ is a
homeomorphism of $[0,\frac{\pi}{2}]$ onto $[0,1]$ and a diffeomorphism of
$(0,\frac{\pi}{2})$ onto $(0,1)$. Therefore, $\Gamma$ is continuous on $(0,1]$
and smooth in $(0,1)$. It is also bounded because $q$ has a positive lower
bound. Finally, $\Gamma(\tau)\to0$ as $\tau\to0$, since $\tau\to0$ corresponds
to $\theta\to0$.
\end{proof}

For $\tau\in(0,1)$, set
$$
\Lambda(\tau): =\frac{2\tau\Gamma'(\tau)}{\Gamma(\tau)}.
$$
If we replaced $\mathcal{G}$ by the projection $\xi\mapsto\xi_1$, we would have $Z=W$,
$\Gamma(\tau)=\sqrt{\tau}$, and $\Lambda\equiv1$. In the next lemma, we prove that $\Lambda$
is positive and compute its values at the endpoints.

\begin{lemma}\label{lem: Lambda}
The function $\Lambda$ is smooth and positive in $(0,1)$. It extends continuously to
$[0,1]$ with endpoint values
$$
\Lambda(0)=\bar\beta\qquad\text{and}\qquad\Lambda(1)=\frac{(p-2)\bar\beta+n-1}{(p-1)\bar\beta+n-2}.
$$
\end{lemma}
\begin{proof}
We express $\Lambda$ in terms of the functions in Lemma \ref{lem: phase}. To this end, we take
the logarithmic derivative of \eqref{eq: Gamma} with respect to $\theta\in(0,\frac{\pi}{2})$
and use \eqref{eq: phase equations} to obtain
$$
\Lambda(\sin^{2}\phi)\,\phi'\cot\phi=\bar\beta\cot\theta-\frac{q'}{q}=\frac{\Theta_2}{\Theta_0\sin\theta},\qquad\text{that is,}\qquad\Lambda(\sin^{2}\phi)=\frac{\Theta_2}{\Theta_1}\tan\phi.
$$
All three functions $\Theta_1$, $\Theta_2$, and $\tan\phi$ are positive in
$(0,\frac{\pi}{2})$, and hence so is the right-hand side. As $\theta\to0$, we have
$\Theta_2\to\bar\beta$, while $\tan\phi$ and $\Theta_1=\Theta_0\phi'\sin\theta$ are both
asymptotic to $\phi'(0)\theta$. This shows that $\Lambda(\tau)\to\bar\beta$ as $\tau\to0$.

For the other endpoint, we let $\theta\to\frac{\pi}{2}$. Then
$\Theta_1\to(p-1)\bar\beta+n-2$ by \eqref{eq: quarter turn}, while $\Theta_2$ and $\cos\phi$
both tend to zero. The derivatives of these two functions at $\frac{\pi}{2}$ are
$$
\Theta_2'\Bigl(\frac{\pi}{2}\Bigr)=-\bar\beta-\bigl((p-2)\bar\beta+n-2\bigr)\Bigl(1+\phi'\Bigl(\frac{\pi}{2}\Bigr)\Bigr)\qquad\text{and}\qquad(\cos\phi)'\Bigl(\frac{\pi}{2}\Bigr)=-\phi'\Bigl(\frac{\pi}{2}\Bigr),
$$
where $\phi'(\frac{\pi}{2})=(p-1)\bar\beta+n-2$ by \eqref{eq: phase equations}. Since
$$
\bar\beta+\bigl((p-2)\bar\beta+n-2\bigr)\bigl((p-1)\bar\beta+n-1\bigr)=\bigl((p-2)\bar\beta+n-1\bigr)\bigl((p-1)\bar\beta+n-2\bigr),
$$
the quotient $\Theta_2/\cos\phi$ tends to $(p-2)\bar\beta+n-1$. This proves the formula
for $\Lambda(1)$.
\end{proof}

We next derive an identity for $\mathcal{G}(\nabla V)$, where $V$ is the meridional profile
of an axially symmetric $p$-harmonic function. In the barrier argument, this identity
replaces equation \eqref{eq: equation for W} for $W$. For each unit vector
$\nu\in\mathbb{R}^{2}_{+}$, set
$$
\omega(\nu): =\frac{\nu_1D\mathcal{G}(\nu)}{\mathcal{G}(\nu)}\in\mathbb{R}^{2}\qquad\text{and}\qquad c(\nu): =\frac{\nu_1^{2}\,D^{2}\mathcal{G}(\nu)\nu^{\perp}\cdot\nu^{\perp}}{\mathcal{G}(\nu)}.
$$

\begin{lemma}\label{lem: Z identity}
Let $a=(0,z_0)$ and $r>0$. Suppose that $v$ is $p$-harmonic in $B_r(a)$ and axially
symmetric about the $x_n$-axis. Let $V$ denote its meridional profile and set
$W=\partial_\rho V$. Then $Z: =\mathcal{G}(\nabla V)$ is smooth in the open set
$$
\bigl\{(\rho,z)\in D_r(z_0) \;:\; \rho>0,\ W(\rho,z)>0\bigr\}.
$$
On this set, write $\nu: =\frac{\nabla V}{|\nabla V|}$, $S: =\frac{\rho\nabla^{2}V}{W}$,
$\omega=\omega(\nu)$, and $c=c(\nu)$. Then
\begin{equation}\label{eq: first order}
S\omega=\frac{\rho\nabla Z}{Z}\qquad\text{and}\qquad A_\nu:S=-(n-2),
\end{equation}
and
\begin{equation}\label{eq: Z identity}
\begin{aligned}
&\frac{\rho^{2}A_\nu:\nabla^{2}Z}{Z}+(n-2)(S\omega)_1+2(p-2)\nu_1(S\nu\cdot\nu^{\perp})(S\omega\cdot\nu^{\perp})\\
&\qquad=(n-2)\omega_1+c\,A_\nu(S\nu^{\perp})\cdot(S\nu^{\perp}),
\end{aligned}
\end{equation}
where the subscript $1$ denotes the first coordinate of a vector.
\end{lemma}
\begin{proof}
Since $\nabla V$ takes values in $\mathbb{R}^{2}_{+}$ on this set, both $V$ and $Z$ are
smooth by Lemma \ref{lem: meridional equations}. We obtain the second identity in
\eqref{eq: first order} by multiplying \eqref{eq: equation for V} by $\rho W^{-1}$. Since
$D\mathcal{G}$ is homogeneous of degree zero, the chain rule gives
$\nabla Z=\nabla^{2}V\,D\mathcal{G}(\nu)$. The first identity in \eqref{eq: first order}
now follows from $Z=|\nabla V|\mathcal{G}(\nu)$ and $W=\nu_1|\nabla V|$.

To prove \eqref{eq: Z identity}, we introduce the operator
$$
L: =A_\nu:\nabla^{2}+\frac{n-2}{\rho}\partial_\rho+b\cdot\nabla
$$
with $b$ as in \eqref{eq: equation for W}. Equation \eqref{eq: equation for W} gives
$LW=(n-2)\rho^{-2}W$. Differentiating \eqref{eq: equation for V} with respect to $z$, as
in the proof of Lemma \ref{lem: meridional equations}, we obtain $L(\partial_zV)=0$. Since
$L$ has no zeroth-order term and $Z=\mathcal{G}(W,\partial_zV)$, the chain rule gives
$$
LZ=\frac{n-2}{\rho^{2}}W\partial_{\xi_1}\mathcal{G}(\nabla V)+\operatorname{tr}\bigl(D^{2}\mathcal{G}(\nabla V)\nabla^{2}VA_\nu\nabla^{2}V\bigr).
$$
The function $\mathcal{G}$ is homogeneous of degree one. Hence,
$D^{2}\mathcal{G}(\xi)\xi=0$ for $\xi\in\mathbb{R}^{2}_{+}$, and the Hessian takes the form
$$
D^{2}\mathcal{G}(\nabla V)=\frac{D^{2}\mathcal{G}(\nu)\nu^{\perp}\cdot\nu^{\perp}}{|\nabla V|}\,\nu^{\perp}\otimes\nu^{\perp}.
$$
Substituting this expression into the formula for $LZ$ and multiplying by
$\rho^{2}Z^{-1}$, we obtain \eqref{eq: Z identity}. Here, the identity
$$
\rho b=2(p-2)\nu_1(S\nu\cdot\nu^{\perp})\nu^{\perp}
$$
follows from
$P_\nu\zeta=(\zeta\cdot\nu^{\perp})\nu^{\perp}$ for $\zeta\in\mathbb{R}^{2}$. We also used
the fact that $\partial_{\xi_1}\mathcal{G}$ is homogeneous of degree zero.
\end{proof}

For the barrier argument, we evaluate \eqref{eq: Z identity} when $\rho\nabla Z/Z$ is a
multiple of $(1,0)$, as is the case for a power of $\rho$. For $\tau\in[0,1]$,
$\lambda>0$, and $\beta\in\mathbb{R}$, write
$$
y: =1-\tau,\qquad A_{11}: =1+(p-2)\tau,\qquad\omega_1: =\tau+\lambda y,\qquad\text{and}\qquad\Sigma: =\tau+(p-1)\lambda^{2}y,
$$
and set
$$
g(\beta): =(p-1)A_{11}\beta^{2}+2(p-1)(n-2)\tau\beta+(n-2)^{2}\tau
$$
and
$$
P(\beta): =-(n-2)\omega_1+P_1\beta+P_2\beta^{2},
$$
where
\begin{align*}
P_1&: =n-2-A_{11}+\frac{2(p-2)(n-2)\tau y\lambda}{\Sigma},\\
P_2&: =A_{11}+\frac{2(p-2)\tau y\bigl(1+(p-1)\lambda\bigr)}{\Sigma}.
\end{align*}
We suppress the dependence on $\tau$ and $\lambda$. When $\lambda=1$, we have $\omega_1=1$
and $\Sigma=1+(p-2)y$, so $P(\beta)$ reduces to the function $\Phi_\beta(\tau)$ defined in
\eqref{def: Phi}.

\begin{lemma}\label{lem: evaluation}
Fix a unit vector $\nu\in\mathbb{R}^{2}_{+}$. Set $\tau: =\nu_1^{2}$ and
$\lambda: =\Lambda(\tau)$. Then
\begin{equation}\label{eq: omega}
\omega(\nu)=\nu_1\nu-\lambda\nu_2\nu^{\perp},
\end{equation}
so the first coordinate of $\omega(\nu)$ is $\omega_1$. For each $\beta\in\mathbb{R}$,
there is a unique symmetric $2\times2$ matrix $S_\beta$ satisfying
$$
S_\beta\,\omega(\nu)=(\beta,0)\qquad\text{and}\qquad A_\nu:S_\beta=-(n-2),
$$
and this matrix satisfies
\begin{equation}\label{eq: evaluation}
\begin{aligned}
-\beta(1-\beta)A_{11}+(n-2)\beta-2(p-2)\nu_1\nu_2\beta\,(S_\beta\nu\cdot\nu^{\perp})&=(n-2)\omega_1+P(\beta),\\
A_\nu(S_\beta\nu^{\perp})\cdot(S_\beta\nu^{\perp})&=\frac{g(\beta)}{\Sigma}.
\end{aligned}
\end{equation}
Moreover,
\begin{equation}\label{eq: c}
c(\nu)=\frac{\Sigma P(\bar\beta)}{g(\bar\beta)}.
\end{equation}
\end{lemma}
\begin{proof}
Suppose first that $\nu_2\neq0$. We differentiate \eqref{eq: profile of G}, noting that
the gradient of $\xi\mapsto\xi_1^{2}|\xi|^{-2}$ at $\xi=\nu$ is $-2\nu_1\nu_2\nu^{\perp}$.
This gives
$$
D\mathcal{G}(\nu)=\Gamma(\tau)\nu-2\nu_1\nu_2\Gamma'(\tau)\nu^{\perp}
$$
and proves \eqref{eq: omega}. If $\nu_2=0$, then $\nu=(1,0)$. In this case,
$D\mathcal{G}(\nu)=(\mathcal{G}(\nu),0)$ by Euler's identity and the evenness of
$\mathcal{G}$ in $\xi_2$. This proves \eqref{eq: omega} in both cases.

Write
$$
S_\beta=\sigma_1\nu\otimes\nu+\sigma_2(\nu\otimes\nu^{\perp}+\nu^{\perp}\otimes\nu)+\sigma_3\nu^{\perp}\otimes\nu^{\perp}.
$$
Since $(1,0)=\nu_1\nu-\nu_2\nu^{\perp}$ and $A_\nu:S_\beta=(p-1)\sigma_1+\sigma_3$, the
conditions on $S_\beta$ reduce to the linear system
$$
\nu_1\sigma_1-\lambda\nu_2\sigma_2=\beta\nu_1,\qquad\nu_1\sigma_2-\lambda\nu_2\sigma_3=-\beta\nu_2,\qquad(p-1)\sigma_1+\sigma_3=-(n-2),
$$
whose determinant is $\Sigma>0$. The unique solution is
$$
\sigma_1=\frac{\beta(\tau-\lambda y)-(n-2)\lambda^{2}y}{\Sigma},\qquad\sigma_3=-\frac{(n-2)\tau+(p-1)\beta(\tau-\lambda y)}{\Sigma}
$$
and
$$
\sigma_2=-\frac{\nu_1\nu_2\bigl((n-2)\lambda+(1+(p-1)\lambda)\beta\bigr)}{\Sigma}.
$$
Since $S_\beta\nu\cdot\nu^{\perp}=\sigma_2$, substitution gives the first identity in
\eqref{eq: evaluation}. To prove the second, set $a_0=p-1$ and $m=n-2$. In the same basis,
we obtain
\begin{align*}
 \Sigma^{2} A_\nu(S_\beta\nu^{\perp})\cdot(S_\beta\nu^{\perp})
 &=\Sigma^{2}(a_0\sigma_2^{2}+\sigma_3^{2})\\
 &=a_0\tau y\bigl[m\lambda+(1+a_0\lambda)\beta\bigr]^{2}\\
 &\quad+\bigl[m\tau+a_0\beta(\tau-\lambda y)\bigr]^{2}\\
 &=\Sigma\,g(\beta).
\end{align*}
This proves \eqref{eq: evaluation}.

To prove \eqref{eq: c}, we apply Lemma \ref{lem: Z identity} to the profile $V_0$ of the
$p$-harmonic function $-u_0$. By \eqref{eq: hodograph}, we have $Z=\rho^{\bar\beta}$ in
$\mathbb{R}^{2}_{+}$. Hence, $\rho\nabla Z/Z=(\bar\beta,0)$, so $S=S_{\bar\beta}$ by
\eqref{eq: first order} and uniqueness. Moreover,
$$
\frac{\rho^{2}\nabla^{2}Z}{Z}=\operatorname{diag}\bigl(\bar\beta(\bar\beta-1),0\bigr).
$$
Since
$(1,0)\cdot\nu^{\perp}=-\nu_2$, we can combine \eqref{eq: Z identity} and
\eqref{eq: evaluation} to obtain $P(\bar\beta)=c(\nu)g(\bar\beta)\Sigma^{-1}$ at each
point of $\mathbb{R}^{2}_{+}$, where $\nu=\nabla V_0/|\nabla V_0|$. By Lemma
\ref{lem: hodograph}, every unit vector in $\mathbb{R}^{2}_{+}$ arises in this way. The
identity \eqref{eq: c} follows since $g(\bar\beta)>0$.
\end{proof}

For $\nu_2\neq0$, differentiating \eqref{eq: profile of G} twice gives
$$
D^{2}\mathcal{G}(\nu)\nu^{\perp}\cdot\nu^{\perp}=\Gamma+2(1-2\tau)\Gamma'+4\tau y\Gamma'',
$$
where we evaluate $\Gamma$ and its derivatives at $\tau=\nu_1^{2}$. In terms of $\Lambda$,
this identity becomes
$$
c(\nu)=(1-\Lambda)(\tau-\Lambda y)+2\tau y\Lambda'.
$$
Comparing this expression with \eqref{eq: c}, we see that $\Lambda$ satisfies
\begin{equation}\label{eq: ODE}
2\tau y\,g(\bar\beta)\Lambda'=\Psi(\tau,\Lambda)\quad\text{in }(0,1),
\end{equation}
where
$$
\Psi(\tau,\lambda): =\Sigma P(\bar\beta)-(1-\lambda)(\tau-\lambda y)g(\bar\beta).
$$
The function $\Psi$ is a polynomial in $\tau$ and $\lambda$ satisfying the endpoint
identities
\begin{equation}\label{eq: values of Psi}
\begin{aligned}
\Psi(0,\lambda)&=(p-1)\lambda(\bar\beta-\lambda)\bigl(\bar\beta+(n-2)\lambda\bigr),\\
\partial_\lambda\Psi(1,\lambda)&=\bigl((p-1)\bar\beta+n-2\bigr)^{2}.
\end{aligned}
\end{equation}
Equation \eqref{eq: ODE} is singular at both endpoints. In the next two lemmas, we compare
$\Lambda$ with explicit curves. In particular, the first comparison shows that $k_n(p)$
exceeds $1+\beta_{*}$, as asserted in Theorem \ref{thm: sharp} \ref{item: degree}.

\begin{lemma}\label{lem: degree}
We have $\beta_{*}<\bar\beta<1$.
\end{lemma}
\begin{proof}
For $\lambda=1$, we have $\Psi(\tau,1)=\Sigma P(\bar\beta)$, where $\Sigma=1+(p-2)y$.
Substituting the definition of $P$, we obtain
$$
\Psi(\tau,1)=\Sigma\bigl(n-2+A_{11}\bar\beta\bigr)(\bar\beta-1)+2(p-2)\tau y\bar\beta(p\bar\beta+n-2).
$$
We first prove the upper bound $\bar\beta<1$. Assume, to the contrary, that
$\bar\beta\geq1$. Then the preceding identity shows that $\Psi(\tau,1)>0$ for
$\tau\in(0,1)$. In addition, Lemma \ref{lem: Lambda} gives
$\Lambda(0)=\bar\beta\geq1$ and $\Lambda(1)\leq1$. In view of \eqref{eq: ODE},
we have $\Lambda'>0$ at every point of $(0,1)$ where $\Lambda=1$, and
consequently $\Lambda-1$ has at most one zero in $(0,1)$. If such a zero
exists, then $\Lambda-1$ is positive at all points to the right of it.

We claim that there are points arbitrarily close to $1$ where $\Lambda<1$.
Indeed, \eqref{eq: values of Psi} shows that
$\partial_\lambda\Psi(1,\lambda)>0$ for every $\lambda$. By the boundedness of
$\Lambda$, there exists $\tau_0\in(0,1)$ such that
$\partial_\lambda\Psi(\tau,\lambda)>0$ whenever $\tau\in[\tau_0,1]$ and
$1\leq\lambda\leq\max\Lambda$. If $\Lambda\geq1$ on an interval $(\tau_1,1)$
for some $\tau_1\geq\tau_0$, then \eqref{eq: ODE} would give
$$
2\tau y\,g(\bar\beta)\Lambda'=\Psi(\tau,\Lambda)\geq\Psi(\tau,1)>0
$$
there. Strict
monotonicity would then imply $\Lambda<\Lambda(1)\leq1$ in $(\tau_1,1)$, a contradiction.
This proves the claim. Since all crossings are upward, we conclude that $\Lambda<1$
throughout $(0,1)$.

By continuity, $\bar\beta=\Lambda(0)\leq1$, so our assumption forces $\bar\beta=1$. In
this case, $\partial_\lambda\Psi(0,1)<0$ by \eqref{eq: values of Psi}. Since
$\Lambda(\tau)\to1$ as $\tau\to0$, we can choose $\tau_2\in(0,1)$ such that
$\partial_\lambda\Psi(\tau,\lambda)<0$ for $\tau\in(0,\tau_2)$ and
$\Lambda(\tau)\leq\lambda\leq1$. For each such $\tau$, we have
$\Psi(\tau,\Lambda(\tau))>\Psi(\tau,1)>0$. Hence, $\Lambda'>0$ in $(0,\tau_2)$, so
$\Lambda>\Lambda(0)=1$ there. This contradicts $\Lambda<1$ and proves $\bar\beta<1$.

It remains to prove the lower bound $\bar\beta>\beta_{*}$. Since $\bar\beta<1$, we have
$\Lambda(0)<1<\Lambda(1)$ by Lemma \ref{lem: Lambda}. Hence, we can choose
$0<\tau_3<\tau_4<1$ such that $\Lambda(\tau_3)=1$ and $\Lambda>1$ on $(\tau_3,\tau_4]$. We
claim that $\Psi(\tau,1)>0$ for some $\tau\in(\tau_3,\tau_4)$. Suppose otherwise. Since
the polynomial $\Psi$ is Lipschitz in $\lambda$ on $[0,1]\times[1,\max\Lambda]$, equation
\eqref{eq: ODE} gives
$$
2\tau y\,g(\bar\beta)(\Lambda-1)'=\Psi(\tau,\Lambda)\leq\Psi(\tau,\Lambda)-\Psi(\tau,1)\leq C(\Lambda-1)\quad\text{in }(\tau_3,\tau_4)
$$
for some constant $C$. Since $2\tau y\,g(\bar\beta)$ is bounded below by a positive
constant on $[\tau_3,\tau_4]$ and $\Lambda(\tau_3)=1$, Gronwall's inequality gives
$\Lambda\leq1$ on $(\tau_3,\tau_4)$. This contradicts our choice of the interval and
proves the claim.

Since $\Psi(\tau,1)=(1+(p-2)y)\Phi_{\bar\beta}(\tau)$, where $\Phi_{\bar\beta}$ is defined
in \eqref{def: Phi}, the claim gives $\Phi_{\bar\beta}(\tau)>0$ for some $\tau\in(0,1)$.
By Lemma \ref{lem: negativity}, we have $\Phi_\beta<0$ on $[0,1]$ for every
$\beta\in(0,\beta_{*})$. By continuity, $\Phi_{\beta_{*}}\leq0$ on $[0,1]$. Hence,
$\bar\beta\notin(0,\beta_{*}]$, or equivalently, $\bar\beta>\beta_{*}$.
\end{proof}

\begin{lemma}\label{lem: lower barrier}
For every $\tau\in[0,1]$, we have $\tau+\Lambda(\tau)y\geq\bar\beta y$.
\end{lemma}
\begin{proof}
Set $J(\tau): =\tau+(\Lambda(\tau)-\bar\beta)y$ for $\tau\in[0,1]$. This function is
continuous and satisfies $J(0)=0$ by Lemma \ref{lem: Lambda}. Moreover,
$J(\tau)\geq\Lambda(\tau)y\geq0$ whenever $\tau\geq\bar\beta y$. It therefore suffices to
prove $J\geq0$ on $(0,\tau_{*})$, where $\tau_{*}: =\frac{\bar\beta}{1+\bar\beta}$. Throughout
this interval, $\tau<\bar\beta y$.

On $(0,1)$, we have $J'=1+\bar\beta-\Lambda+y\Lambda'$. We insert \eqref{eq: ODE} and obtain
$$
2\tau y\,g(\bar\beta)J'=H(\tau,\Lambda(\tau)),\qquad\text{where}\qquad H(\tau,\lambda): =2\tau y\,g(\bar\beta)(1+\bar\beta-\lambda)+y\Psi(\tau,\lambda).
$$
We first evaluate $H$ along the curve $\omega_1=\bar\beta y$, which the graph of $\Lambda$
meets exactly at the zeros of $J$. For $\tau\in(0,\tau_{*})$, let
$t: =\bar\beta y-\tau\in(0,\bar\beta y)$ and $\lambda: =\frac{t}{y}$. With this choice, we
have
$$
\omega_1=\bar\beta y,\qquad y\Sigma=\tau y+(p-1)t^{2},\qquad y(1+\bar\beta-\lambda)=1,
$$
and
$$
y(1-\lambda)(\tau-\lambda y)=(y-t)(\tau-t).
$$
Moreover, the definition of $P$ gives
$$
P(\bar\beta)=\bar\beta\Bigl((n-2)\tau-A_{11}(1-\bar\beta)+\frac{2(p-2)\tau y\bigl((n-2+(p-1)\bar\beta)\lambda+\bar\beta\bigr)}{\Sigma}\Bigr).
$$
Together with the identity
$$
2\tau-(y-t)(\tau-t)=\bar\beta y(1+2\tau-\bar\beta y),
$$
these formulas show that $H(\tau,\lambda)=K$, where
\begin{align*}
K: ={}&\bar\beta\Bigl(\bigl((n-2)\tau-A_{11}(1-\bar\beta)\bigr)\bigl(\tau y+(p-1)t^{2}\bigr)\\
&\qquad+2(p-2)\tau y\bigl((n-2+(p-1)\bar\beta)t+\bar\beta y\bigr)+y(1+2\tau-\bar\beta y)g(\bar\beta)\Bigr).
\end{align*}
We claim that $K>0$. To obtain a lower bound for $K$, we discard the nonnegative terms
$(n-2)\tau(\tau y+(p-1)t^{2})$ and $2(p-2)\tau y(n-2+(p-1)\bar\beta)t$, as well as the
middle term of $g(\bar\beta)$. Recall that $\bar\beta<1$ by Lemma \ref{lem: degree}. Since
$t<\bar\beta y$, we have
$$
y(1+2\tau-\bar\beta y)\bar\beta^{2}-(1-\bar\beta)t^{2}\geq\bar\beta^{2}y\bigl(1+2\tau-\bar\beta y-(1-\bar\beta)y\bigr)=3\bar\beta^{2}\tau y.
$$
Since $1+2\tau-\bar\beta y\geq1-\bar\beta$ and $\tau<\bar\beta y$, we also have
$$
y(1+2\tau-\bar\beta y)(n-2)^{2}\tau\geq(1-\bar\beta)\tau y
$$
and
$$
2(p-2)\bar\beta\tau y^{2}\geq(p-2)(1-\bar\beta)\tau^{2}y.
$$
Using the identity
$$
A_{11}(1-\bar\beta)\tau y=(1-\bar\beta)\tau y+(p-2)(1-\bar\beta)\tau^{2}y,
$$
we multiply the first inequality by $(p-1)A_{11}$ and add the other two
to obtain
$$
K\geq3(p-1)A_{11}\bar\beta^{3}\tau y>0.
$$

Suppose now that $J(\tau_2)<0$ for some $\tau_2\in(0,\tau_{*})$. Set
$$
\tau_1: =\sup\{\tau\in[0,\tau_2] \;:\; J(\tau)\geq0\}.
$$
By continuity, $J(\tau_1)=0$ and
$J<0$ on $(\tau_1,\tau_2]$. If $\tau_1>0$, then $J'(\tau_1)\leq0$. However, $J(\tau_1)=0$
implies $\Lambda(\tau_1)=\frac{t}{y}$, where we evaluate $t$ and $y$ at $\tau_1$. The
preceding calculation gives $2\tau_1y\,g(\bar\beta)J'(\tau_1)=K>0$, a contradiction.

Hence, $\tau_1=0$, and $\Lambda(\tau)<\bar\beta-\frac{\tau}{y}$ for $\tau\in(0,\tau_2]$. By
\eqref{eq: values of Psi}, we have
$$
\partial_\lambda H(0,\bar\beta)=\partial_\lambda\Psi(0,\bar\beta)=-(p-1)(n-1)\bar\beta^{2}<0.
$$
Since both $\Lambda(\tau)$ and $\bar\beta-\frac{\tau}{y}$ tend to $\bar\beta$ as
$\tau\to0$, we can choose $\tau_3\in(0,\tau_2]$ such that $H(\tau,\cdot)$ is strictly
decreasing on $[\Lambda(\tau),\bar\beta-\frac{\tau}{y}]$ for every $\tau\in(0,\tau_3)$.
For each such $\tau$, we obtain
$$
2\tau y\,g(\bar\beta)J'(\tau)=H(\tau,\Lambda(\tau))>H\Bigl(\tau,\bar\beta-\frac{\tau}{y}\Bigr)=K>0.
$$
Thus, $J$ is strictly increasing on $(0,\tau_3)$, so $J>J(0)=0$ there. This contradicts
$J<0$ on $(0,\tau_2]$.
\end{proof}

To determine the sign of the contact expression, we first establish
two algebraic inequalities for arbitrary $\lambda>0$.
In the application below, Lemma \ref{lem: lower barrier} ensures
that the additional hypothesis of the second inequality holds.

\begin{lemma}\label{lem: algebra}
Let $\tau\in[0,1]$, $\lambda>0$, and $\beta>0$. Then
\begin{equation}\label{eq: algebra 1}
\omega_1g(\beta)+(n-2)\tau P(\beta)>0.
\end{equation}
If, in addition, $\omega_1\geq\beta y$, then
\begin{equation}\label{eq: algebra 2}
P'(\beta)g(\beta)-P(\beta)g'(\beta)>0,
\end{equation}
where primes denote differentiation with respect to $\beta$.
\end{lemma}
\begin{proof}
The terms independent of $\beta$ cancel on the left-hand side of
\eqref{eq: algebra 1}, leaving
$$
\omega_1g(\beta)+(n-2)\tau P(\beta)=\beta\Bigl((p-1)A_{11}\omega_1\beta+(n-2)\tau\bigl(P_1+2(p-1)\omega_1\bigr)+(n-2)\tau P_2\beta\Bigr).
$$
Here, $\omega_1>0$ and $P_2>0$. Moreover,
$$
P_1+2(p-1)\omega_1=n-3+p\tau+2(p-1)\lambda y+\frac{2(p-2)(n-2)\tau y\lambda}{\Sigma}\geq0
$$
since $n\geq3$. This proves \eqref{eq: algebra 1}.
For the proof of \eqref{eq: algebra 2}, we expand the left-hand side in powers of $\beta$
and find
$$
P'(\beta)g(\beta)-P(\beta)g'(\beta)=(n-2)^{2}\tau\bigl(P_1+2(p-1)\omega_1\bigr)+2(n-2)^{2}\tau P_2\beta+(p-1)\beta B,
$$
where
$$
B: =2(n-2)A_{11}\omega_1+\beta\bigl(2(n-2)\tau P_2-A_{11}P_1\bigr).
$$
The first two terms in this expansion are nonnegative, so it suffices to show that $B>0$. We
insert the definitions of $P_1$ and $P_2$ and obtain
$$
B=(n-2)A_{11}\bigl(2\omega_1-\beta(1-2\tau)\bigr)+\beta A_{11}^{2}+\frac{2(p-2)(n-2)\beta\tau y}{\Sigma}\bigl(2\tau-\lambda(1-p\tau)\bigr).
$$
By assumption, $\omega_1\geq\beta y$. Therefore,
$2\omega_1-\beta(1-2\tau)\geq\beta$, and the first term is bounded from below
by $(n-2)\beta$. If $p\tau\geq1$, then the last term is nonnegative. If
$p\tau<1$, we note that $2\tau-\lambda(1-p\tau)\geq-\lambda$ and infer from
the bound $\Sigma\geq2\lambda\sqrt{(p-1)\tau y}$ that
$$
\frac{2(p-2)\tau y\lambda}{\Sigma}\leq(p-2)\sqrt{\frac{\tau y}{p-1}}<\frac{p-2}{\sqrt{p(p-1)}}<1,
$$
so that the last term is greater than $-(n-2)\beta$. In either case, we obtain
$B\geq\beta A_{11}^{2}>0$.
\end{proof}

We next consider the contact expression arising in the barrier argument. For
$\beta\in[0,\bar\beta]$ and $\tau\in[0,1]$, we set
\begin{equation}\label{def: Phi bar}
\bar\Phi_\beta(\tau): =P(\beta)-\frac{P(\bar\beta)}{g(\bar\beta)}\,g(\beta),
\end{equation}
where $P$ and $g$ are evaluated at $\tau$ and $\lambda=\Lambda(\tau)$. In view
of \eqref{eq: evaluation} and \eqref{eq: c}, the right-hand side is equal to
the difference between the two sides of \eqref{eq: Z identity} with
$S=S_\beta$ and with $\rho^{2}\nabla^{2}Z/Z$ replaced by
$\operatorname{diag}(\beta(\beta-1),0)$. This choice corresponds to a point of
contact between $Z$ and a multiple of $\rho^{\beta}$. The function
$\bar\Phi_\beta$ takes over the role of $\Phi_\beta$ in the endpoint argument.

In the next proposition, the contact expression is bounded from above by a
negative constant multiple of the distance to the endpoint $\bar\beta$.

\begin{proposition}\label{prop: contact function}
There exists $\kappa=\kappa(n,p)>0$ such that
\begin{equation}\label{eq: endpoint deficit}
 \bar\Phi_\beta(\tau)\le -\kappa(\bar\beta-\beta)
 \quad\text{for all }\ 0\le\beta\le\bar\beta,\quad 0\le\tau\le1.
\end{equation}
\end{proposition}
\begin{proof}
Fix $\tau\in[0,1]$ and set $\lambda=\Lambda(\tau)$, which is positive by
Lemma \ref{lem: Lambda}. The polynomial
$$
Q(\beta): =g(\bar\beta)P(\beta)-P(\bar\beta)g(\beta)
$$
has degree at most two in $\beta$ and vanishes at $\beta=\bar\beta$. Hence,
$Q(\beta)/(\beta-\bar\beta)$ extends to an affine function of $\beta$, and it
suffices to find positive lower bounds for this function at $\beta=\bar\beta$
and at $\beta=0$ that are uniform in $\tau$. At $\beta=\bar\beta$, the function
takes the value
$$
Q'(\bar\beta)=P'(\bar\beta)g(\bar\beta)-P(\bar\beta)g'(\bar\beta)>0
$$
by \eqref{eq: algebra 2}, where the additional hypothesis holds by
Lemma \ref{lem: lower barrier}. To find the value at $\beta=0$, we use
$P(0)=-(n-2)\omega_1$ and $g(0)=(n-2)^{2}\tau$. This gives
$$
-\frac{Q(0)}{\bar\beta}=\frac{n-2}{\bar\beta}\Bigl(\omega_1g(\bar\beta)+(n-2)\tau P(\bar\beta)\Bigr)>0
$$
by \eqref{eq: algebra 1}. We divide both values by $g(\bar\beta)$ and consider
them as functions of $\tau$. They are strictly positive and continuous on
$[0,1]$ because
$$
\min_{[0,1]}\Lambda>0\qquad\text{and}\qquad g(\bar\beta)\geq(p-1)\bar\beta^{2}>0.
$$
Let $\kappa$ be the smaller of their two minima. By affine interpolation, we
have
\[
 \frac{Q(\beta)}{(\beta-\bar\beta)g(\bar\beta)}
 \ge\kappa\qquad (0\le\beta<\bar\beta).
\]
Since $Q(\beta)=g(\bar\beta)\bar\Phi_\beta(\tau)$ and
$\bar\Phi_{\bar\beta}(\tau)=0$, this yields \eqref{eq: endpoint deficit}.
\end{proof}

We point out that the bound in \eqref{eq: endpoint deficit} is linear in
$\bar\beta-\beta$. This makes it possible to absorb the localization error at
the point of contact by varying the logarithmic slope, while the barrier
remains comparable to the critical power.

\begin{proposition}\label{prop: sharp decay}
Let $R>0$, and let $a=(0,z_0)$ be a point on the $x_n$-axis. Suppose that $v$
is $p$-harmonic in $B_{2R}(a)$ and axially symmetric about this axis, and
denote its meridional profile by $V$. Then there is a constant $C=C(n,p)$ such
that
\begin{equation}\label{eq: sharp decay}
 |\partial_\rho V(\rho,z_0)|
 \le C\left(\frac{\rho}{R}\right)^{\bar\beta}
 \sup_{B_{3R/2}(a)}|Dv|,\qquad 0<\rho<R .
\end{equation}
\end{proposition}
\begin{proof}
For brevity, we write $b=\bar\beta$, and we recall that $b\in(0,1)$ by Lemma
\ref{lem: degree}. After a translation and a scaling, we may assume that $a=0$
and $R=1$. If $Dv$ vanishes identically in $B_{3/2}$, then there is nothing to
prove. Otherwise, we argue as in the proof of Proposition \ref{prop: decay}
and set
$$
M=\sup_{B_{3/2}}|Dv|>0,\qquad W=\partial_\rho V,\qquad h(z)=1-z^{2},
$$
and
\[
 E=\{(\rho,z): |z|<1,\ 0<\rho<\varepsilon h(z)\},\qquad
 0<\varepsilon\le 1/4 .
\]
It follows from Lemma \ref{lem: hodograph} that $\mathcal{G}$ can be extended
continuously by zero to $\{\xi_1=0\}$. We claim that there is a constant
$C_3=C_3(n,p)\ge1$ such that
\begin{equation}\label{eq: bounds for G}
 C_3^{-1}\xi_1\le\mathcal{G}(\xi)\le C_3|\xi|
 \qquad(\xi_1\ge0).
\end{equation}
The upper bound holds because $\Gamma$ is bounded. For the lower bound, we use
\eqref{eq: Gamma} to write
\[
 \frac{\Gamma(\sin^{2}\phi(\theta))}{\sin\phi(\theta)}
 =\frac{\sin^{b}\theta}{kq(\theta)\sin\phi(\theta)}.
\]
This quotient is positive and continuous for $0<\theta\le\pi/2$, and it tends
to infinity as $\theta\downarrow0$ because $\phi'(0)>0$ and $b<1$. Hence, it
has a positive lower bound, and the claim follows. As a consequence,
$Z=\mathcal{G}(\max\{W,0\},\partial_zV)$ is continuous on $\overline E$,
vanishes on the axis, and satisfies
\begin{equation}\label{eq: Z and W}
 W\le C_3Z,\qquad 0\le Z\le C_3 M.
\end{equation}

In order to define the barrier, we let $\gamma=b/2$ and set
\[
 x=\frac{\rho}{\varepsilon h(z)},\qquad
 \psi=C_3M x^{b} e^{\gamma(1-x)},\qquad
 B=\frac{d\log\psi}{d\log x}=b-\gamma x.
\]
Our aim is to find $\varepsilon$ and $\delta\in(0,1]$, depending only on $n$
and $p$, such that $Z^{\delta}\le\psi^{\delta}$ in $E$. Assume, on the
contrary, that
$$
\sup_E(Z^{\delta}-\psi^{\delta})>0.
$$
Since $Z$ vanishes on the axis, including at both tips of $E$, and $\psi$
tends to $C_3M$ on the remaining part of the boundary, the supremum of the
difference is attained in $E$. At every such maximum point, we have $W>0$, and
hence $Z$ is smooth near the contact point. We use the notation
$\nu,S,\omega,c$ of Lemma \ref{lem: Z identity} and set
$\tau=\nu_1^{2}\in(0,1]$. At the contact point, we put
\[
 s=(\psi/Z)^{\delta},\quad t=sB,\quad
 \mu=\rho h'/h,\quad d=(1,-\mu).
\]
Then we have $0<s<1$, $0<t<B<b$, $|\mu|\le 2\varepsilon x$, and
$\rho^{2}/h\le\varepsilon^{2} x^{2}$. From the first- and second-order
conditions at the maximum, we obtain
\begin{align*}
 S\omega=\rho\nabla Z/Z&=td,\\
 \rho^{2}\nabla^{2}Z/Z&\le
 s\,\rho^{2}\nabla^{2}\psi/\psi-(1-\delta)s(1-s)B^{2}d\otimes d= :T.
\end{align*}
Since
$$
\rho\nabla\log x=d,\qquad xB'(x)=-\gamma x,\qquad\text{and}\qquad \rho^{2}\nabla^{2}\log x=\operatorname{diag}\Bigl(-1,\mu^{2}+\frac{2\rho^{2}}{h}\Bigr),
$$
we have
\[
 \frac{\rho^{2}\nabla^{2}\psi}{\psi}
 =(B^{2}-\gamma x)d\otimes d
   +B\,\operatorname{diag}(-1,\mu^{2}+2\rho^{2}/h).
\]
Substitution yields
\[
 T=\bigl(t^{2}+\delta t(B-t)-s\gamma x\bigr)d\otimes d
   +t\,\operatorname{diag}(-1,\mu^{2}+2\rho^{2}/h).
\]
In particular,
\[
 T_{11}=-t(1-t)+\delta t(B-t)-s\gamma x,\qquad
 |T_{12}|+|T_{22}|\le C\varepsilon x .
\]

Let $S_t$ denote the matrix in Lemma \ref{lem: evaluation}.
The difference $S-S_t$ satisfies the system
\[
 (S-S_t)\omega=(0,-t\mu),\qquad A_\nu:(S-S_t)=0.
\]
The system has bounded coefficients, and its determinant
$\Sigma=\tau+(p-1)\Lambda(\tau)^{2}(1-\tau)$ has a positive minimum
on $[0,1]$ by Lemma \ref{lem: Lambda}. We also have uniform bounds
for $S_t$ and
$c(\nu)$ by Lemma \ref{lem: evaluation} and \eqref{eq: c}, respectively.
Solving the system gives $|S-S_t|\le C\varepsilon x$ uniformly as
$\nu_1$ tends to zero. The first term in \eqref{eq: Z identity} is bounded from
above by $A_\nu:T$. In the remaining terms, we replace $S$ by $S_t$, which
causes an error of at most $C\varepsilon x$. Since $S_t\omega=(t,0)$ and
$\nu^{\perp}\cdot(t,0)=-t\nu_2$, we arrive at
\begin{align*}
 0\le{}&-t(1-t)A_{11}+(n-2)t
 -2(p-2)\nu_1\nu_2 t(S_t\nu\cdot\nu^{\perp})\\
 &-(n-2)\omega_1-c\,A_\nu(S_t\nu^{\perp})\cdot(S_t\nu^{\perp})\\
 &+A_{11}\bigl(\delta t(B-t)-s\gamma x\bigr)+C\varepsilon x .
\end{align*}
The sum of the first two lines is $\bar\Phi_t(\tau)$ by \eqref{eq: evaluation},
\eqref{eq: c}, and \eqref{def: Phi bar}. We drop the nonpositive term
$-A_{11}s\gamma x$ and obtain
\begin{align*}
 0&\le\bar\Phi_t(\tau)+(p-1)\delta t(B-t)+C\varepsilon x\\
  &\le\bigl(-\kappa+(p-1)\delta+C\varepsilon/\gamma\bigr)(b-t).
\end{align*}
Here, the second inequality uses \eqref{eq: endpoint deficit}, $t<1$, and
$b-t\ge b-B=\gamma x$. The constants in the error bounds depend only on $n$ and
$p$, and we can therefore choose
\[
 \delta=\min\{1,\kappa/(3(p-1))\},\qquad
 \varepsilon=\min\{1/4,\gamma\kappa/(3C)\}.
\]
With these values, the upper bound above is at most $-\kappa(b-t)/3<0$, which
is a contradiction.

We conclude that $Z\le\psi$ in $E$. The same argument applies to $-v$. We
evaluate both estimates at $z=0$ and use \eqref{eq: Z and W} to obtain
$$
|W(\rho,0)|\leq C_3^{2}e^{\gamma}M\Bigl(\frac{\rho}{\varepsilon}\Bigr)^{b}\quad\text{for }0<\rho<\varepsilon.
$$
For $\varepsilon\le\rho<1$, it is enough to use $|W|\le M$, and
\eqref{eq: sharp decay} follows.
\end{proof}

We next compare the axial exponent in \eqref{eq: main axial} with the planar
exponent in \eqref{eq: planar exponent}. For this comparison, it is enough to
know the first equation in \eqref{eq: phase equations} and its endpoint data.

\begin{proposition}\label{prop:axial-comparison}
For every $n\geq3$ and $p>2$, we have
\[
 \bar\beta=k_n(p)-1>\beta_2.
\]
\end{proposition}

\begin{proof}
We write $m=n-2$ and $K=p-1$, and we set $A=K\bar\beta$ and $a=K\beta_2$. We
have to show that $A>a$. The planar exponent of Iwaniec and
Manfredi \cite{IM89} satisfies
\[
 a=\frac{K+1+\sqrt{(K+1)^{2}+12K}}{6}>1,
 \qquad K=\frac{a(3a-1)}{a+1}.
\]
By Lemma \ref{lem: phase}, the angle $\phi$ in \eqref{eq: polar gradient} is a
smooth increasing bijection of $[0,\pi/2]$ onto itself, and it satisfies
\[
 \phi'(\theta)=
 \frac{A-m\cos(\theta+\phi)\sin\phi/\sin\theta}{\cos^{2}(\theta+\phi)+K\sin^{2}(\theta+\phi)}
 \qquad (0<\theta\leq\pi/2).
\]
At the endpoints, we have $\phi'(0)=A/(1+m)$ and $\phi'(\pi/2)=A+m$. We take
$x=\tan^{2}\phi$ as the independent variable and set
\[
 R(x)=\frac{\tan\phi}{\tan\theta},\qquad
 B(x,r)=\frac{x-r}{1+x},\qquad
 G(x,r)=\frac{Kx(1+r)^{2}+(x-r)^{2}}{(1+x)^{2}} .
\]
The two identities
\[
 \frac{\sin\phi}{\sin\theta}\cos(\theta+\phi)=-B(x,R),
 \qquad
 \frac{\sin\phi}{\sin\theta}\sin(\theta+\phi)
 =\sin\phi\cos\phi\,(1+R)
\]
give $A+mB(x,R)>0$ and
\begin{equation}\label{eq:axial-ratio}
 2x R'(x)
 = R-\left(\frac{\sin\phi}{\sin\theta}\right)^{2}
           \frac{d\theta}{d\phi}
 = R-\frac{G(x,R)}{A+mB(x,R)} .
\end{equation}
From the values of $\phi'$ at the endpoints, we obtain
\[
 R(0)=\frac{A}{1+m},\qquad R(\infty)=\frac{1}{A+m}.
\]

To prove $A>a$, we compare $R$ with an explicit function. In the planar case
$m=0$ and $A=a$, a direct substitution shows that
\[
 R_{\mathrm{pl}}(x)=\frac{a+x}{1+ax}
\]
solves \eqref{eq:axial-ratio}. For $m>0$, we keep the fractional linear form,
but we prescribe the endpoint values $s/(1+m)$ and $1/(s+m)$, where $s$ is
close to $a$. This leads to
\[
 Y_s(x)=\frac{s+cx}{1+m+(s+m)cx}
\]
with a constant $c>0$ that we can still choose. This constant is determined
by the requirement that the derivative of $(1+Y_s)^{-1}$ at zero be the same
as the corresponding derivative for the planar family $(s+x)/(1+sx)$. This
condition reads
\[
 \left.\frac{d}{dx}\frac{1}{1+Y_s(x)}\right|_{x=0}
 =\frac{c(s-1)}{s+m+1}=\frac{s-1}{s+1},
\]
and therefore $c=(s+m+1)/(s+1)$. With this choice of $c$, we claim that $Y_s$
is a strict supersolution of \eqref{eq:axial-ratio} with $A$ replaced by $s$,
provided that $s$ is sufficiently close to $a$. To prove the claim, we set
\[
 X=\frac{s+m+1}{s+1}\,x,\qquad
 d=1+m+(s+m)X,\qquad Y_s(x)=\frac{s+X}{d}.
\]
Since $s>1$, the function $Y_s$ is decreasing, and hence
$s+mB(x,Y_s)\geq s-mY_s(0)=s/(1+m)>0$. For $Y=Y_s$, define
\[
 P_s(x)=(1+x)^{2}d^{3}
 \left[(2xY'-Y)\bigl(s+mB(x,Y)\bigr)+G(x,Y)\right].
\]
This polynomial has degree at most four and vanishes at zero.
Indeed, writing $h=s+X$ and $D=s(1+x)d+m(xd-h)$, we obtain
\begin{align*}
 P_s(x)={}&(1+x)D\bigl(2X[d-(s+m)h]-hd\bigr)\\
          &+d\bigl(Kx(d+h)^{2}+(xd-h)^{2}\bigr).
\end{align*}
The constant terms cancel, as do the terms of degree five.
At $s=a$, we substitute $K=a(3a-1)/(a+1)$ and collect powers of $X$
to obtain
\[
 P_a(x)=m(a-1)\sum_{j=1}^{4} c_j X^{j},
\]
where
\begin{align*}
 c_1&=a(2a+m+1),\\
 c_2&=\frac{a(a^{2}+2am+7a+2m^{2}+8m+6)}{a+m+1},\\
 c_3&=\frac{2a^{3}+5a^{2}+3a+(8a^{2}+4a-1)m+(6a-1)m^{2}}{a+m+1},\\
 c_4&=\frac{(a+m)(3a^{2}+3am+a+m-2)}{a+m+1}.
\end{align*}
Since $a>1$ and $m>0$, all four coefficients are strictly positive.
Keeping $K$ fixed, we use continuity to choose $s>a$ so close to
$a$ that the coefficients of $x,x^{2},x^{3},x^{4}$ in $P_s$ remain
strictly positive. In particular, $P_s(x)>0$ for every
$x>0$, as claimed.

Suppose that $A\leq a$. Then
\[
 R(0)<Y_s(0)=\frac{s}{1+m},\qquad
 R(\infty)>Y_s(\infty)=\frac{1}{s+m}.
\]
At the first point $x>0$ where the two functions agree, we must have
$R'\geq Y_s'$. On the other hand, we have $s+mB(x,R)>A+mB(x,R)>0$ at this
point, and we infer from \eqref{eq:axial-ratio} and the strict positivity of
$P_s$ that
\[
 2xR'=Y_s-\frac{G(x,Y_s)}{A+mB(x,Y_s)}
 <Y_s-\frac{G(x,Y_s)}{s+mB(x,Y_s)}
 <2xY_s',
\]
which is a contradiction. This proves that $A>a$.
\end{proof}

The passage from the estimate of the transverse derivative to a bound for the
full gradient is based on a compactness argument. The following lemma can be
regarded as a quantitative version of the fact that every $p$-harmonic
function of one variable is affine.

\begin{lemma}\label{lem: axial improvement}
Let $a$ be a point on the $x_n$-axis, and let $v$ be $p$-harmonic and axially
symmetric about this axis in a neighborhood of $\overline{B_r(a)}$. Set
\[
 H(s)=\sup_{B_s(a)}|Dv-Dv(a)|,\qquad
 D(s)=\sup_{B_s(a)}|D_{x'}v|,\qquad 0<s\le r .
\]
Then the inequality
\begin{equation}\label{eq: axial improvement}
 H(r/2)\le\tfrac{1}{4} H(r)+C D(r)
\end{equation}
holds with a constant $C$ depending only on $n$ and $p$.
\end{lemma}
\begin{proof}
We argue by contradiction and assume that the estimate does not hold. Then,
for every integer $j\ge1$, there exist a function $u_j$, a center $a_j$, and a
radius $r_j$ as in the lemma such that
\[
 H_j(r_j/2)>\tfrac{1}{4} H_j(r_j)+jD_j(r_j).
\]
Here, we denote by $H_j$ and $D_j$ the quantities associated with $u_j$ and
$a_j$. Since $H_j(r_j/2)\le H_j(r_j)$, it follows that $H_j(r_j)>0$ and
$D_j(r_j)/H_j(r_j)<3/(4j)$. We now define
\[
 v_j(x)=\frac{u_j(a_j+r_jx)-u_j(a_j)}{r_jH_j(r_j)},\qquad
 q_j=Dv_j(0),\qquad w_j(x)=v_j(x)-q_j\cdot x.
\]
Then each $v_j$ is $p$-harmonic in $B_1$, and, by axial symmetry, the vector
$q_j$ is parallel to $e_n$. Therefore, we have $w_j(0)=0$, $Dw_j(0)=0$, and
\begin{equation}\label{eq: axial normalization}
 \sup_{B_1}|Dw_j|=1,\qquad
 \sup_{B_{1/2}}|Dw_j|>\tfrac{1}{4},\qquad
 \sup_{B_1}|D_{x'}w_j|\longrightarrow0 .
\end{equation}

We first consider the case of a bounded sequence $(q_j)$. After extraction of
a subsequence, we may assume that $q_j\to q$. Since $v_j(0)=0$ and the
gradients $Dv_j$ are uniformly bounded in $B_1$, it follows from Lemma
\ref{lem: classical estimate} that a further subsequence of $(v_j)$ converges
in $C^{1}_{\loc}(B_1)$ to a function $v$. Passing to the limit in the weak
formulation, we see that $v$ is $p$-harmonic. Moreover, the identity
$D_{x'}v_j=D_{x'}w_j$ and \eqref{eq: axial normalization} show that
$D_{x'}v=0$, and therefore $v$ is a function of $x_n$ only. For functions of
this kind, the equation states that the one-dimensional flux is locally
constant, and thus it is constant on $(-1,1)$. Consequently, $v$ is affine,
and the same is true for the limit of $w_j$.

If $(q_j)$ is unbounded, then, after passing to a subsequence, we have
$|q_j|\to\infty$ and $q_j/|q_j|\to e$ for some unit vector $e$. If
$|q_j|\ge2$, then
\[
 \frac{1}{2}\le\frac{|q_j+sDw_j|}{|q_j|}\le\frac{3}{2}
 \quad\text{in } B_1,\qquad 0\le s\le1 .
\]
In particular, the gradient $Dv_j$ has no zeros, so that $v_j$ is smooth by
Lemma \ref{lem: smoothness}. We can therefore differentiate the equation, and
we see that each $\partial_iw_j$ solves
\[
 \div\bigl(N_jD(\partial_iw_j)\bigr)=0,\qquad
 N_j=|q_j|^{2-p}D\mathcal{A}(q_j+Dw_j).
\]
As in \eqref{eq: uniform ellipticity}, the matrices $N_j$ are uniformly
elliptic, with ellipticity constants depending only on $p$. It now follows from
\eqref{eq: axial normalization} and \cite[Theorem 8.24]{GT01} that the
gradients $Dw_j$ are uniformly H\"older continuous on compact subsets of $B_1$.
Hence, a subsequence satisfies $w_j\to w$ in $C^{1}_{\loc}(B_1)$. To find the
equation for $w$, we subtract the constant flux $\mathcal{A}(q_j)$ and write
\[
 \frac{\mathcal{A}(q_j+Dw_j)-\mathcal{A}(q_j)}{|q_j|^{p-2}}
 =\left(\int_0^{1} |q_j|^{2-p}D\mathcal{A}(q_j+sDw_j)\,ds\right)Dw_j .
\]
By \eqref{eq: derivative of A}, the matrix in parentheses converges uniformly
to $A_e$. We can thus pass to the limit in the weak formulation and obtain
$\div(A_e Dw)=0$ in $B_1$. Since $D_{x'}w=0$, this equation reduces to
$(A_e)_{nn}\partial_{nn}w=0$, and therefore $w$ is affine.

In both cases, a subsequence of $Dw_j$ converges uniformly on
$\overline{B_{1/2}}$ to a constant vector. This vector is zero because
$Dw_j(0)=0$, which contradicts the second condition in
\eqref{eq: axial normalization}.
\end{proof}

\begin{proof}[Proof of Theorem \ref{thm: sharp}]
In part \ref{item: degree}, the first chain of inequalities follows from
Theorem \ref{thm: gap} \ref{item: gap} and Lemma \ref{lem: degree}. The
comparison with $\beta_2$ is Proposition \ref{prop:axial-comparison}.

We next prove part \ref{item: sharp local}. Estimate
\eqref{eq: main transverse} is contained in Proposition \ref{prop: sharp decay}.
For \eqref{eq: main axial}, let $H$ and $D$ be as in
Lemma \ref{lem: axial improvement}, and write
$$
b=\bar\beta\qquad\text{and}\qquad M=\sup_{B_{3R/2}(a)}|Dv|.
$$
Let $0<r\le R/2$ and $|z-z_0|<r$, and set $a_z=(0,z)$. Then
$B_R(a_z)\subset B_{3R/2}(a)$ and $B_{3R/4}(a_z)\subset B_{5R/4}(a)$, so we can
apply \eqref{eq: sharp decay} at $a_z$ with radius $R/2$. In view of
\eqref{eq: gradient in cylindrical coordinates}, this gives
\[
 D(r)\le C M(r/R)^{b} .
\]
By \eqref{eq: axial improvement}, we have $H(r/2)\le H(r)/4+CM(r/R)^{b}$. For
$r_j=2^{-j}R/2$, this means that
\[
 \frac{H(r_{j+1})}{(r_{j+1}/R)^{b}}
 \le\frac{2^{b}}{4}\,\frac{H(r_j)}{(r_j/R)^{b}}+2^{b} CM .
\]
Since $2^{b}/4<1$ and $H(R/2)\le2M$, the desired bound at all dyadic radii
follows by iteration. The function $H$ is monotone, and therefore
\eqref{eq: main axial} holds for $0<r\le R/2$. For $R/2<r\le R$, we use
$H(r)\le2M$.

To see that the exponent is sharp, consider the function $u_0$ in
\eqref{eq: KS function} and balls centered at the origin. On the axis, we have
$|Du_0(te_n)-Du_0(0)|=k|t|^{b}$ for $t>0$. On the equator, we have
$f(\pi/2)=-q(\pi/2)\ne0$ by \eqref{eq: phase} and \eqref{eq: quarter turn}, and
the magnitude of the transverse derivative is $k|f(\pi/2)|\rho^{b}$. Hence,
neither of the two estimates holds with a larger exponent.

It remains to prove part \ref{item: sharp Liouville}, which we derive from a
quantitative estimate. If
\[
 L=\liminf_{s\to\infty}s^{-k}\osc_{B_s}u<\infty,
\]
then for every $a$ on the axis and every $r>0$, we have
\begin{equation}\label{eq: limiting gradient}
 \sup_{B_r(a)}|Du-Du(a)|\le C L r^{b} .
\end{equation}
To prove this, choose a sequence $s_j\to\infty$ that realizes the lower limit,
and set $R_j=s_j/4$. For fixed $a,r$, we have $B_{3R_j}(a)\subset B_{s_j}$ and
$r<R_j$ if $j$ is sufficiently large. We combine \eqref{eq: main axial} with
Lemma \ref{lem: classical estimate} on $B_{3R_j}(a)$ and find
\[
 \sup_{B_r(a)}|Du-Du(a)|
 \le C(r/R_j)^{b}\sup_{B_{3R_j/2}(a)}|Du|
 \le C r^{b} s_j^{-k}\osc_{B_{s_j}}u .
\]
Passing to the limit proves \eqref{eq: limiting gradient}. In particular,
if $L=0$, then $Du$ is constant. Conversely, an affine function has
oscillation $O(s)$ on $B_s$, so $L=0$ because $k>1$.
Finally, suppose that $u(x)=o(|x|^{k})$. For every $\epsilon>0$,
we can choose $C_\epsilon$ so that $|u(x)|\le C_\epsilon+\epsilon|x|^{k}$
for all $x$. This implies $L=0$ and completes the proof.
\end{proof}

\section{The planar endpoint and the weighted equation}\label{sec:disk}

Throughout this section, we set $m=n-2$. For $y\in\mathbb{R}^{2}$, let
$D_r(y)$ denote the planar disk centered at $y$. In particular,
$D_r((0,z_0))$ coincides with $D_r(z_0)$ in Section \ref{section 2}.
As before, $D_r$ denotes the disk centered at the origin.
We write the reciprocal of the exponent in \eqref{eq: planar exponent} as
\[
 \lambda: =\frac{1}{\beta_2}=\frac{\sqrt{p^{2}+12(p-1)}-p}{2}.
\]
Hence, $\lambda^{2}+p\lambda=3(p-1)$ and $1<\lambda<3$.

\begin{theorem}[Uniform estimate on meridional disks]\label{thm:disk}
Let $0\leq d\leq 1/2$ and let $V\in W^{1,p}_{\loc}(D_1)$ be a weak
solution of
\begin{equation}\label{eq:diskPDE}
 \div\big((1+d x_1)^{m}|\nabla V|^{p-2}\nabla V\big)=0
 \qquad\text{in }D_1 .
\end{equation}
Then
\begin{equation}\label{eq:diskHolder}
 [\nabla V]_{C^{0,\beta_2}(D_{1/2})}
 \leq C(n,p)\sup_{D_1}|\nabla V|.
\end{equation}
\end{theorem}

For $d=0$, the weight is constant, and \eqref{eq:diskHolder} yields
Theorem~\ref{thm:planar} by scaling. We give the details at the end
of this section.

To apply this estimate in the proof of Theorem \ref{thm:uniform},
let $U$ be the meridional profile of an axially symmetric
$p$-harmonic function. Suppose that $D_R(y_0)$ lies in the domain
of $U$, where $y_0=(\rho_0,z_0)$ and $\rho_0\geq2R$.
Then the rescaled function $V(x)=R^{-1}U(\rho_0+Rx_1,z_0+Rx_2)$
satisfies \eqref{eq:diskPDE} with $d=R/\rho_0$. Consequently,
\[
 [\nabla U]_{C^{0,\beta_2}(D_{R/2}(y_0))}
 \leq C(n,p) R^{-\beta_2}\sup_{D_R(y_0)}|\nabla U|.
\]
We prove the estimate directly at the endpoint. We first classify
the planar limits at the critical growth order and then introduce two
fluxes to measure the size of these limits.

For $\theta\in\mathbb{R}$, put $e(\theta)=(\cos\theta,\sin\theta)$ and
$e^{\perp}(\theta)=(-\sin\theta,\cos\theta)$.

\begin{lemma}\label{lem:diskRigidity}
Let $h$ be a $p$-harmonic function in $\mathbb{R}^{2}$ satisfying
\begin{equation}\label{eq:diskNorm}
 \nabla h(0)=0,\qquad \sup_{D_1}|\nabla h|=1,\qquad
 \sup_{D_L}|\nabla h|\leq C_0 L^{\beta_2}\quad(L\geq1).
\end{equation}
Then $P=\nabla h$ is a homeomorphism of $\mathbb{R}^{2}$ onto itself.
For some $\vartheta\in\mathbb{R}$, its inverse satisfies
\begin{equation}\label{eq:diskModel}
 P^{-1}(qe)=q^{\lambda}\left(A e
       +\frac{A'}{\lambda+1}e^{\perp}\right),
 \quad A(\theta)=\frac{\lambda+1}{2}\cos(2\theta+\vartheta)
\end{equation}
for every $q>0$ and $\theta\in\mathbb{R}$. In particular, $P$ is homogeneous
of degree $\beta_2$, and
$$
\min_{\partial D_1}|P|=\Bigl(\frac{2}{\lambda+1}\Bigr)^{\beta_2}.
$$

\end{lemma}

\begin{proof}
Following the planar method of \cite{BI87,IM89}, we apply the
hodograph argument at infinity. By \cite[Proposition 3]{BI87}, the
complex gradient $F=h_{x_1}-i h_{x_2}$ is quasiregular, and
\eqref{eq:diskNorm} shows that it is nonconstant. The global Sto\"ilow
factorization theorem gives $F=Q\circ\chi$, where $\chi$ is an
orientation-preserving quasiconformal homeomorphism of the plane
fixing infinity and $Q$ is an entire function. We use standard results
on planar quasiconformal mappings; see Astala, Iwaniec, and
Martin \cite{AIM09}. In particular, both $\chi$ and $\chi^{-1}$ grow
at most polynomially at infinity. To see this, conjugate each map by
inversion. The inverse of the resulting map is locally H\"older
continuous at the origin. By \eqref{eq:diskNorm},
$Q=F\circ\chi^{-1}$ also grows at most polynomially.
Thus, $Q$ is a polynomial of degree $N\geq1$.

Near infinity, $Q(w)/w^{N}$ has a holomorphic $N$th root. Multiplying this
root by $w$, we obtain a holomorphic $N$th root $g$ of $Q$ satisfying
$g(w)=c w+O(1)$ with $c\neq0$. Therefore, $g$ is conformal near infinity, and
there we define $\eta=g\circ\chi$. We identify the plane with $\mathbb{C}$ and
set, for all sufficiently large $q$,
\[
 H(q,\theta)=\eta^{-1}\big(q^{1/N}e^{-i\theta/N}\big),
 \qquad \theta\in\mathbb{R}/(2\pi N\mathbb{Z}).
\]
In complex notation, we have $F=\eta^{N}$ and $P=\overline F$, and hence
$P(H(q,\theta))=q e(\theta)$. The loop $H(q,\cdot)$ is simple, and it winds
around the origin once in the clockwise direction. Moreover, $|H|$ tends to
infinity uniformly, and its growth in $q$ is at most polynomial.

On every local sheet over $q e(\theta)$, the map $H$ is quasiconformal up to a
reflection, and it belongs to $W^{1,2}_{\loc}$. Since $P(H(q,\theta))\ne0$,
the gradient $P$ is smooth in a neighborhood of $H(q,\theta)$, and the Sobolev
chain rule can be applied to $P\circ H$. This gives $D^{2}h(H)D_P H=I$ almost
everywhere, where $D_P H$ is the derivative with respect to Cartesian gradient
coordinates. As the gradient does not vanish, the equation for $h$ takes the
form $(p-1)B_{11}+B_{22}=0$ in the frame $(e,e^{\perp})$, where $B=D^{2}h(H)$
denotes the Hessian. Consequently, the inverse $D_P H$ of this matrix is
symmetric and satisfies $(D_P H)_{11}+(p-1)(D_P H)_{22}=0$. Setting $t=\log q$
and writing $H=a e+c_1 e^{\perp}$, we have
\begin{equation}\label{eq:inversepolar}
 qD_P H=
 \begin{pmatrix}a_t&a_\theta-c_1\\ (c_1)_t&a+(c_1)_\theta\end{pmatrix}.
\end{equation}
On the cylinder, we thus arrive at the weak identities
\begin{equation}\label{eq:inverseSystem}
 a_t=-(p-1)\big(a+(c_1)_\theta\big),\qquad (c_1)_t=a_\theta-c_1 .
\end{equation}

For every angular frequency $\omega=j/N$ with $j\in\mathbb{Z}$, the Fourier
coefficients of $(a,c_1)$ satisfy a linear system with constant coefficients.
The matrix of this system and its eigenvalues are given by
\[
 M_\omega=\begin{pmatrix}-(p-1)&-i(p-1)\omega\\ i\omega&-1\end{pmatrix},
 \qquad
 \sigma_{\pm}(\omega)=
 \frac{-p\pm\sqrt{(p-2)^{2}+4(p-1)\omega^{2}}}{2}.
\]
Note that the two eigenvalues are distinct. Since $H$ grows at most
polynomially in $q$, only finitely many positive exponents can occur. On the
other hand, the sum of the modes with negative exponents converges uniformly
to zero as $t\to\infty$. To see this, we observe that the Fourier coefficients
are uniformly bounded at any fixed large $t_0$ and that the spectral
projections
$$
\frac{M_\omega-\sigma_{\mp} I}{\sigma_{\pm}-\sigma_{\mp}}
$$
are also bounded uniformly in $\omega$. For large $|\omega|$, we have
$\sigma_-(\omega)\leq-c_p|\omega|$ and $\sigma_{+}(\omega)>0$. Thus, the
series of decaying modes converges absolutely and uniformly for $t\geq t_0+1$
and tends to zero at infinity. The modes with exponent zero are bounded.

Since $|H|\to\infty$, at least one positive exponent occurs. Let
$\sigma=\sigma_{+}(\omega)$ be the largest such exponent, where
$\omega=j/N>1$. Combining the frequencies $\pm\omega$ and using
the second equation of the system, we obtain, uniformly in $\theta$,
\[
 q^{-\sigma}H(q,\theta)=
 A(\theta)e(\theta)+\frac{A'(\theta)}{\sigma+1}e^{\perp}(\theta)+o(1),
 \qquad A(\theta)=C_1\cos(\omega\theta+\vartheta),\quad C_1>0 .
\]
The leading term never vanishes. In the rotating frame, it traces
an ellipse $j$ times clockwise as the frame rotates $N$ times
counterclockwise. Its winding number is therefore $N-j$. Comparing
this number with the winding number of the inverse loop gives
$N-j=-1$. On the other hand, $q=|P(H)|\leq C|H|^{\beta_2}$ for
large $q$, so $\sigma\geq1/\beta_2$. Since $\sigma_{+}$ is strictly
increasing on $(0,\infty)$ and $\sigma_{+}(2)=\lambda$, we obtain
\[
 \lambda\leq\sigma_{+}(1+1/N)\leq\lambda .
\]
It follows that $N=1$.

Consequently, $F$ is a global homeomorphism. The inverse $H$ and
the system \eqref{eq:inverseSystem} extend to all $q>0$ with period
$2\pi$ in $\theta$. Since $P(0)=0$, $H$ tends uniformly to zero as
$t\to-\infty$. This rules out nonpositive exponents at every
frequency. Only the frequencies $\pm2$ remain, both with exponent
$\lambda$. The minimum of $|H(1,\theta)|$ is $2C_1/(\lambda+1)$.
By homogeneity and the normalization $\sup_{D_1}|P|=1$, this
minimum equals one, proving \eqref{eq:diskModel}. Since
$$
\max_\theta|H(1,\theta)|=\frac{\lambda+1}{2},
$$
homogeneity also gives
the stated minimum of $|P|$ on the unit circle.
\end{proof}

The angular factor in \eqref{eq:diskModel} suggests a choice of two fluxes.
For $a$ in the span of $a_1(\theta)=\cos(2\theta)$ and
$a_2(\theta)=\sin(2\theta)$, define
\[
 K_a(qe)=q^{-\lambda}\left(a e+\frac{a'}{\lambda+1}e^{\perp}\right)
 \qquad(q>0).
\]
In the frame $(e,e^{\perp})$, we set $c_1=a'/(\lambda+1)$ and compute
\[
 q^{\lambda+1}DK_a=
 \begin{pmatrix}-\lambda a&a'-c_1\\ -\lambda c_1&a+c_1'\end{pmatrix},
 \qquad
 \frac{DK_a+DK_a^{T}}{2}
 =-\frac{\lambda a}{p-1}q^{-\lambda-1}
 \big(I+(p-2)e\otimes e\big).
\]
Indeed, $a''=-4a$ and $(\lambda-3)/(\lambda+1)=-\lambda/(p-1)$.
Wherever $\nabla V=qe\neq0$, equation \eqref{eq:diskPDE} gives
\[
 \big(I+(p-2)e\otimes e\big):D^{2}V
 =-\frac{md}{1+d x_1}V_{x_1}.
\]
Consequently,
\begin{equation}\label{eq:diskDiv}
 \div K_a(\nabla V)
 =\frac{\lambda a}{p-1}q^{-\lambda-1}
   \frac{md}{1+d x_1}V_{x_1},
 \qquad
 |\div K_{a_i}(\nabla V)|\leq C(n,p)q^{-\lambda}.
\end{equation}
If $\nabla V$ is nonzero on $\partial D_r(y)$, define
\[
 \mathcal F(V;y,r)=
 \left(\int_{\partial D_r(y)}
 K_{a_i}(\nabla V)\cdot\mathbf n\,ds\right)_{i=1,2},
\]
where $\mathbf n$ denotes the outer unit normal.

For any $h$ satisfying the hypotheses of Lemma \ref{lem:diskRigidity},
both divergences vanish away from the origin. We claim that
\begin{equation}\label{eq:diskFlux}
 |\mathcal F(h;0,1)|=F_p>0
\end{equation}
for a constant independent of $h$. To compute this constant,
consider the level curve $H(1,\theta)$ in \eqref{eq:diskModel}.
This simple closed curve bounds the domain $\{|\nabla h|<1\}$.
It is oriented clockwise since
\[
 \det(H,H_\theta)=-\lambda\big(A^{2}/(p-1)+(A'/(\lambda+1))^{2}\big)<0.
\]
The fluxes across $\partial D_1$ and across the level curve coincide. To see
this, we compare both with the flux across a circle that encloses the two
curves and apply the divergence theorem. Along the level curve, the outward
unit normal times the arclength element is
\[
 JH_\theta\,d\theta
 =\lambda\left(\frac{A}{p-1}e+\frac{A'}{\lambda+1}e^{\perp}\right)d\theta,
 \qquad J(v_1,v_2)=(-v_2,v_1).
\]
Since $|\nabla h|=1$ on this curve, we find that the flux corresponding to
$a_i$ is
\[
 \lambda\int_0^{2\pi}\left(
   \frac{a_i A}{p-1}+\frac{a_i'A'}{(\lambda+1)^{2}}\right)d\theta.
\]
The amplitude of $A$ is given in \eqref{eq:diskModel}, and the sine and cosine
modes are orthogonal. We therefore obtain
\[
 F_p=\frac{\pi\lambda(\lambda+1)}{2}
       \left(\frac{1}{p-1}+\frac{4}{(\lambda+1)^{2}}\right)>0 .
\]

Before we prove the uniform decay on disks, we collect the local estimates
that are needed for compactness. If $d>0$, then the function
\[
 v(X',X_n)=V(|X'|-1/d,X_n)
\]
is $p$-harmonic in the inverse image of $D_1$ in $\mathbb{R}^{n}$. This is
verified by integrating the test functions over the angular variables and
using the radial Jacobian $|X'|^{m}$. The projection onto the two meridional
variables is $1$-Lipschitz, and the chain rule gives
$|Dv(X)|=|\nabla V(|X'|-1/d,X_n)|$. In the case $d=0$, we extend $V$ to be
constant in the remaining $n-2$ variables.

In either case, we can apply Lemma \ref{lem: classical estimate} to the
extended function and restrict the resulting estimates to a meridian. It
follows that a uniform bound for the gradient implies uniform local
$C^{1,\eta}$ bounds after a constant has been subtracted, and the same
argument applies on every disk with positive weight. Wherever the gradient
norm is bounded away from zero, the difference quotient argument and the
Schauder estimates in the proof of Lemma \ref{lem: smoothness} also give local
smoothness and uniform local Hessian bounds.

\begin{proof}[Proof of Theorem \ref{thm:disk}]
If the supremum in \eqref{eq:diskHolder} is infinite or zero,
the conclusion is immediate. Otherwise, we normalize so that
$$
\sup_{D_1}|\nabla V|=1.
$$
For $y\in D_{1/2}$ and $0<r\leq1/4$, set
\[
 M_y(r)=\sup_{D_r(y)}|\nabla V|,\qquad E_y(r)=r^{-\beta_2}M_y(r).
\]
We first prove
\begin{equation}\label{eq:diskSmall}
 E_y(r)\leq C(n,p)\qquad\text{if }|\nabla V(y)|\leq r^{\beta_2}.
\end{equation}
Suppose the estimate fails. Choose solutions $V_j$, parameters $d_j$,
centers $y_j$, and radii $\ell_j$ satisfying the smallness condition
such that $E_j(\ell_j)\to\infty$. Here, $M_j,E_j$ denote the
corresponding functions. By continuity, we can choose
$r_j\in[\ell_j,1/4]$ such that
\[
 E_j(r_j)=L_j=\max_{[\ell_j,1/4]} E_j\longrightarrow\infty .
\]
Since $M_j(r_j)\leq 1$, we have $r_j\to0$.
The bound $E_j(1/4)\leq4^{\beta_2}$ ensures the existence of a first
radius $t_j>r_j$ satisfying $E_j(t_j)=L_j/2$ for all large $j$. We also
have $t_j\to0$ because $M_j(t_j)\leq1$.

Take any $s_j\in[r_j,t_j]$ and define
\[
 h_j(x)=\frac{V_j(y_j+s_j x)-V_j(y_j)}{s_j M_j(s_j)} .
\]
The parameter in the rescaled equation satisfies $d_j s_j/(1+d_j(y_j)_1)\to0$.
By construction, we have
$$
\sup_{D_1}|\nabla h_j|=1\qquad\text{and}\qquad |\nabla h_j(0)|\leq\frac{\ell_j^{\beta_2}}{M_j(s_j)}\leq\frac{2}{L_j}.
$$
Moreover, for every fixed $L\geq1$ and all sufficiently large $j$, we have
\[
 \sup_{D_L}|\nabla h_j|
 =L^{\beta_2}\frac{E_j(Ls_j)}{E_j(s_j)}\leq2 L^{\beta_2}.
\]
By the local estimates above, a subsequence of $(h_j)$ converges in
$C^{1}_{\loc}(\mathbb{R}^{2})$. Passing to the limit in the weak equation, we
see that the limit function is $p$-harmonic in the plane and satisfies
\eqref{eq:diskNorm}. It then follows from Lemma \ref{lem:diskRigidity} and
\eqref{eq:diskFlux} that, uniformly in $s_j$,
\[
 \min_{\partial D_1}|\nabla h_j|\geq c_p>0,\qquad
 |\mathcal F(h_j;0,1)|=F_p+o(1).
\]
Indeed, if one of these estimates were to fail along a sequence of scales,
then a subsequence of the corresponding rescaled functions would still
converge to one of the classified limits, and we would arrive at a
contradiction.

As a consequence, in the whole closed annulus $r_j\leq |x-y_j|\leq t_j$, we
have
$$
|\nabla V_j(x)|\geq\frac{c_p}{2}L_j|x-y_j|^{\beta_2}.
$$
Using the divergence theorem together with \eqref{eq:diskDiv} and the identity
$\lambda \beta_2=1$, we obtain
\[
 \big|\mathcal F(V_j;y_j,t_j)-\mathcal F(V_j;y_j,r_j)\big|
 \leq C L_j^{-\lambda}\int_{r_j}^{t_j} s^{1-\lambda \beta_2}\,ds
 \leq C L_j^{-\lambda}t_j.
\]
On the other hand, by homogeneity, we have
\[
 |\mathcal F(V_j;y_j,s_j)|
 =s_j M_j(s_j)^{-\lambda}|\mathcal F(h_j;0,1)|
 =E_j(s_j)^{-\lambda}(F_p+o(1)).
\]
We use this formula at the radii $r_j$ and $t_j$, where $E_j$ is equal to $L_j$
and $L_j/2$, respectively. After multiplication by $L_j^{\lambda}$, the reverse
triangle inequality gives $(2^{\lambda}-1)F_p\leq o(1)$, which is a
contradiction. This proves \eqref{eq:diskSmall}.

To deduce \eqref{eq:diskHolder}, set $q=|\nabla V(y)|$. If $q=0$, then
\eqref{eq:diskSmall} is sufficient. If $q>0$, we set
$$
s=\min\Bigl\{\frac{1}{4},q^{1/\beta_2}\Bigr\}.
$$
Then $M_y(s)\leq Cq$ by \eqref{eq:diskSmall} if $s<1/4$ and by the
normalization if $s=1/4$. Hence, the gradient of
$(V(y+s x)-V(y))/(s q)$ is uniformly bounded in $D_1$ and has norm one at the
origin. By the local estimates above, the gradient norm is at least $1/2$ in a
fixed disk centered at the origin, and the Hessian is uniformly bounded in a
smaller disk $D_c$. After scaling back, we have
\[
 |\nabla V(x)-\nabla V(y)|
 \leq C q |x-y|/s\leq C |x-y|^{\beta_2}
 \qquad (|x-y|\leq c s),
\]
since $q\leq4^{\beta_2}s^{\beta_2}$. For larger distances, the bound
$C|x-y|^{\beta_2}$ follows from $M_y(s)\leq Cq$ if $c s<|x-y|\leq s$, from
\eqref{eq:diskSmall} at radius $|x-y|$ if $s<|x-y|\leq1/4$, and from the
normalization if $|x-y|>1/4$. This proves \eqref{eq:diskHolder}.
\end{proof}

\begin{proof}[Proof of Theorem \ref{thm:planar}]
After a translation, we may assume that $y_0=0$. To bound the gradient, we
apply Lemma \ref{lem: classical estimate} in dimension two to disks of radius
$R/2$ centered in $D_{3R/2}$. This gives
\[
 M: =\sup_{D_{3R/2}}|\nabla V|\leq C(p)R^{-1}\osc_{D_{2R}}V .
\]
For each $x\in D_R$, we apply Theorem \ref{thm:disk} to the function
$z\mapsto (2/R)V(x+Rz/2)$ on $D_1$. In this case, $d=0$ and the weight is
identically one, so we may take $n=3$. We obtain
\[
 [\nabla V]_{C^{0,\beta_2}(D_{R/4}(x))}
 \leq C(p)R^{-\beta_2}M .
\]
If $x,y\in D_R$ satisfy $|x-y|\geq R/4$, then
$$
|\nabla V(x)-\nabla V(y)|\leq2M\leq2M\Bigl(\frac{4|x-y|}{R}\Bigr)^{\beta_2}.
$$
Together with the bound for $M$, these two estimates prove
\eqref{eq:planar-endpoint}.

To prove that the exponent is optimal, let $H$ denote the map on the
right-hand side of \eqref{eq:diskModel} for $\vartheta=0$. In the rotating
frame $(e,e^{\perp})$, the curve $H(1,\cdot)$ traces an ellipse twice
clockwise, and therefore its winding number in fixed coordinates is $-1$. In
the derivation of \eqref{eq:diskFlux}, we found that $\det(H,H_\theta)<0$ at
$q=1$. Thus, radial projection maps this curve diffeomorphically onto the unit
circle. By homogeneity, the map has a smooth inverse $P=H^{-1}$ on the
punctured plane. This inverse is homogeneous of degree $\beta_2$. Substituting
into \eqref{eq:inversepolar} and \eqref{eq:inverseSystem}, we see that $DH$ is
symmetric and satisfies $(DH)_{11}+(p-1)(DH)_{22}=0$ in the frame
$(e,e^{\perp})$. By inversion of this matrix, we find that $DP$ is symmetric
and that $(p-1)(DP)_{11}+(DP)_{22}=0$ for $e=P/|P|$. Using the symmetry and
Euler's identity, we see that the function
\[
 v(x): =\frac{x\cdot P(x)}{1+\beta_2}
 \qquad\text{satisfies}\qquad \nabla v=P.
\]
Consequently, $v$ is $p$-harmonic in the punctured plane. If we set $v(0)=0$,
then $v$ becomes a function of class $C^{1}$ on the whole plane. Since
$$
\int_{\partial D_r}|\nabla v|^{p-1}\,ds=O\bigl(r^{1+(p-1)\beta_2}\bigr),
$$
an integration by parts shows that the weak equation also holds across the
origin. Furthermore, for every unit vector $\xi$ and every $t>0$, we have
\[
 |\nabla v(t\xi)-\nabla v(0)|=t^{\beta_2}|P(\xi)|,
 \qquad |P(\xi)|>0 .
\]
This excludes any larger H\"older exponent at the origin.
\end{proof}

\section{The uniform estimate and its optimality}\label{sec:axial-combination}

Throughout this section, we keep the notation $m=n-2$ and
$\bar\beta=k_n(p)-1$. In order to combine the meridional estimate with the
pointwise bound on the axis, we first estimate the oscillation of the gradient
in terms of its deviation from a constant vector.

\begin{lemma}\label{lem:axial-off-axis}
Suppose that $u$ is $p$-harmonic and axially symmetric about a line $\ell$ in
a neighborhood of $\overline{B_s(x)}$, and that $0<s\leq\dist(x,\ell)/2$.
Then, for every constant vector $q\in\mathbb{R}^{n}$, we have
\begin{equation}\label{eq:axial-off-axis}
 [Du]_{C^{0,\beta_2}(B_{s/2}(x))}
 \leq C s^{-\beta_2}\sup_{B_s(x)}|Du-q|,
\end{equation}
where the constant $C$ depends only on $n$ and $p$.
\end{lemma}

\begin{proof}
We put
$$
H=\sup_{B_s(x)}|Du-q|.
$$
Clearly, we may assume that $H>0$. Suppose first that $|q|\leq 2H$, so that
$|Du|\leq 3H$ in $B_s(x)$. With $\ell$ taken as the $x_n$-axis, we write
$x=(\delta e,x_n)$, where $\delta=\dist(x,\ell)$ and $|e|=1$. Then the
rescaled profile
\[
 V(\xi)=s^{-1}u\bigl((\delta+s\xi_1)e,x_n+s\xi_2\bigr)
 \qquad (\xi\in D_1)
\]
is a solution of
\[
 \div\bigl((1+d\xi_1)^{m}|\nabla V|^{p-2}\nabla V\bigr)=0,
 \qquad d=s/\delta\leq1/2.
\]
To see this, we note that, in cylindrical coordinates, the volume element
contains the factor $\rho^{m}$ and the gradient has no angular component.
Given a test function with compact support in $D_1$, we multiply its pullback
by a smooth angular cutoff function with integral one and with support
sufficiently close to $e$. In this way, we obtain a test function supported in
$B_s(x)$. The weak equation now follows by integrating in the angular
variables.

We can therefore apply Theorem \ref{thm:disk} to obtain
\[
 [\nabla V]_{C^{0,\beta_2}(D_{1/2})}
 \leq C\sup_{D_1}|\nabla V|\leq 3CH.
\]
For $y=(y',y_n)\in B_{s/2}(x)$, we set
\[
 T(y)=s^{-1}(|y'|-\delta,y_n-x_n),\qquad \omega(y)=y'/|y'|.
\]
Then we have $T(y)\in D_{1/2}$ and
\[
 Du(y)=\bigl(\partial_1 V(T(y))\omega(y),\partial_2 V(T(y))\bigr).
\]
The maps $T$ and $\omega$ are Lipschitz continuous with constants at most
$1/s$ and $C/\delta$, respectively. It follows that, for all
$y,z\in B_{s/2}(x)$,
\[
 |Du(y)-Du(z)|
 \leq CH\left[\left(\frac{|y-z|}{s}\right)^{\beta_2}
                 +\frac{|y-z|}{\delta}\right]
 \leq CH\left(\frac{|y-z|}{s}\right)^{\beta_2}.
\]

Next, suppose that $|q|>2H$. Set $w(\xi)=u(x+s\xi)/(s|q|)$ in $B_1$.
Since $1/2<|Dw|<3/2$, the function $w$ is smooth. The interior gradient
estimate for $p$-harmonic functions in Lemma~\ref{lem: classical estimate}
yields a uniform bound for $Dw$ in $C^{0,\eta}(B_{3/4})$ for some
$\eta=\eta(n,p)>0$. Differentiating the equation shows that
$w_i=\partial_i w-q_i/|q|$ solves
\[
 \div\bigl(A\,Dw_i\bigr)=0,\qquad
 A=|Dw|^{p-2}
 \left(I+(p-2)\frac{Dw\otimes Dw}{|Dw|^{2}}\right).
\]
The ellipticity bounds and the $C^{0,\eta}(B_{3/4})$ norm of $A$ depend only
on $n$ and $p$. Hence, by the interior Schauder estimate for equations in
divergence form \cite[Theorem 8.32]{GT01}, we have
\[
 \sup_{B_{1/2}}|Dw_i|
 \leq C\sup_{B_{3/4}}|w_i|\leq C H/|q|.
\]
In the original variables, this gives
$$
\sup_{B_{s/2}(x)}|D^{2}u|\leq\frac{CH}{s}
$$
and hence \eqref{eq:axial-off-axis}.
\end{proof}

\begin{proof}[Proof of Theorem \ref{thm:uniform}]
By translation and scaling, it is enough to consider the ball $B_2$ and to
estimate the gradient in $B_1$. Without loss of generality, we may assume that
the oscillation of $u$ on $B_2$ is finite. We denote the axis by $\ell$ and
set
\[
 M=\sup_{B_{7/4}}|Du|\leq C\osc_{B_2}u
\]
in view of the interior gradient estimate. If $a\in\ell\cap B_{9/8}$, then we
have $B_{1/2}(a)\subset B_{7/4}$. Applying \eqref{eq: main axial} at scale
$1/4$ yields
\begin{equation}\label{eq:axial-centered}
 |Du(z)-Du(a)|\leq CM |z-a|^{\bar\beta}
 \qquad(z\in B_{1/4}(a)).
\end{equation}
The strict inequality $\bar\beta>\beta_2$ follows from
Proposition \ref{prop:axial-comparison}.

Fix $x,y\in B_1$ and set $r=|x-y|$ and
$\delta=\dist(x,\ell)$. For $r\geq1/32$, the bound
$|Du(x)-Du(y)|\leq2M$ suffices. Assume $0<r<1/32$.
If $\delta\geq1/8$, applying Lemma~\ref{lem:axial-off-axis} with
$s=1/16$ and $q=0$ yields $|Du(x)-Du(y)|\leq CM r^{\beta_2}$.

If $\delta<1/8$, let $a$ be the orthogonal projection of $x$ onto
$\ell$. Then $a\in B_{9/8}$. For $r\geq\delta/4$, we have
$|x-a|\leq4r$ and $|y-a|\leq5r<1/4$. Hence,
\eqref{eq:axial-centered} gives
\[
 |Du(x)-Du(y)|\leq CM r^{\bar\beta}\leq CM r^{\beta_2}.
\]
For $r<\delta/4$, we take $s=\delta/2$ and $q=Du(a)$ in
Lemma~\ref{lem:axial-off-axis}. Since $B_s(x)\subset B_{3\delta/2}(a)$,
\eqref{eq:axial-centered} gives
\[
 |Du(x)-Du(y)|
 \leq C(r/\delta)^{\beta_2}\sup_{B_s(x)}|Du-Du(a)|
 \leq CM r^{\beta_2}\delta^{\bar\beta-\beta_2}
 \leq CM r^{\beta_2}.
\]
The constants are independent of the position of $\ell$. Scaling back
to the original ball yields the desired bound.

It remains to prove the optimality. Let $v$ be the planar $p$-harmonic
function of degree $1+\beta_2$ constructed in the proof of
Theorem~\ref{thm:planar}. On a fixed disk, this function will be approximated
by meridional profiles as the distance to the axis tends to infinity. For
$L>6$, let $V_L$ be a minimizer of
\[
 \int_{D_3}(1+\xi_1/L)^{m}|\nabla V|^{p}\,d\xi
 \qquad\text{over } V\in v+W^{1,p}_0(D_3).
\]
By the maximum principle, $\|V_L\|_{L^{\infty}(D_3)}$ is bounded uniformly in
$L$. Moreover, we have $V_L\to v$ strongly in $W^{1,p}(D_3)$ as $L\to\infty$.
Indeed, subtracting the weak equations and testing the difference with
$V_L-v$, we infer from the uniform monotonicity that
\[
 \|\nabla V_L-\nabla v\|_{L^{p}(D_3)}^{p-1}
 \leq C\|(1+\xi_1/L)^{m}-1\|_{L^{\infty}(D_3)}
       \|\nabla v\|_{L^{p}(D_3)}^{p-1}.
\]
The functions
\[
 u_L(x)=V_L(|x'|-L,x_n),\qquad x\in B_2(Le_1),
\]
are axially symmetric with respect to the $x_n$-axis. That they are also
$p$-harmonic is seen by integrating in cylindrical coordinates. Here, the
weight in the planar equation is precisely $|x'|^{m}/L^{m}$, and the angular
integral of every compactly supported test function, extended by zero, is a
test function in $D_3$.

Assume now that the uniform estimate holds for some $\gamma\in(\beta_2,1]$. By
restriction to the meridian $x'=(L+\xi_1)e_1$, $x_n=\xi_2$, we then obtain a
uniform bound for $[\nabla V_L]_{C^{0,\gamma}(D_1)}$. Together with the strong
convergence and compactness, this implies that
$\nabla v\in C^{0,\gamma}(D_{1/2})$. This is impossible, since $\nabla v$ is
homogeneous of degree $\beta_2$ and does not vanish identically. Hence, an
estimate with a larger exponent cannot hold with a constant independent of the
distance to the axis.
\end{proof}

\begin{proof}[Proof of Corollary \ref{cor:natural}]
Let $\sigma=p\beta_2/2>1$. If the oscillation of $u$ on $B_{2R}(x_0)$ is
infinite, then \eqref{eq:natural} is trivially satisfied, and the local
regularity is obtained by applying the case of finite oscillation on compactly
contained balls. If $u$ is constant, the assertion is obvious. After a
translation and a scaling, we may therefore assume that $x_0=0$, $R=1$, and
$\osc_{B_2}u=1$. Applying Lemma~\ref{lem: classical estimate} and
Theorem~\ref{thm:uniform} on interior balls of fixed radius and using the
gradient bound for pairs of points at larger mutual distance, we obtain
\[
 \sup_{B_{3/2}}|Du|+[Du]_{C^{0,\beta_2}(B_{3/2})}\leq C.
\]
If $x\in B_1$ is a critical point, then $|G(y)|\leq C|y-x|^{\sigma}$ for all
$y\in B_{3/2}$, and hence $DG(x)=0$. If $x\in B_1$ is not a critical point, we
set $q=|Du(x)|$ and $s=cq^{1/\beta_2}$, where $c=c(n,p)>0$ is chosen so small
that $s\leq1/4$ and $q/2\leq |Du|\leq 3q/2$ in $B_{2s}(x)$. Then the rescaled
function
\[
 w(\xi)=\frac{u(x+s\xi)-u(x)}{sq}
\]
has a uniformly H\"older continuous gradient in $B_2$, whose magnitude lies
between $1/2$ and $3/2$. The interior estimates in the proof of
Lemma~\ref{lem: smoothness} provide bounds for $D^{2}w$ and $D^{3}w$ on $B_1$.
As $\mathcal{V}$ is homogeneous of degree $p/2$ and smooth on the
corresponding annulus in gradient space, we conclude that
\[
 \sup_{B_s(x)}|D^{j}G|\leq C q^{p/2}s^{-j}=C' s^{\sigma-j},
 \qquad j=1,2.
\]
In particular, $DG$ is bounded in $B_1$.

Given $x,y\in B_1$, assume $|Du(x)|\geq|Du(y)|$. If both gradients
vanish, then $DG(x)=DG(y)=0$. Otherwise, choose $s$ at $x$ as above.
For $|x-y|\geq s$, the first derivative bounds at the two points yield
$$
|DG(x)-DG(y)|\leq Cs^{\sigma-1}\leq C|x-y|^{\mu}.
$$
For $|x-y|<s$, integrating along the segment yields
\[
 |DG(x)-DG(y)|\leq C |x-y|s^{\sigma-2}\leq C |x-y|^{\mu},
\]
since $\mu\leq1$ and $\mu\leq\sigma-1$. Scaling back proves
\eqref{eq:natural}. Applying the estimate on interior balls gives
the local assertion.
\end{proof}

\subsection*{Acknowledgements}
The results of this paper are based on the author's ideas. The large
language models GPT-6.2 Astra (OpenAI) and Claude Fable 5.2 (Anthropic)
were used throughout the paper to develop and check the proofs under the
author's direction. The author verified all statements and proofs and
takes full responsibility for the content.

\subsection*{Funding}
This work was supported by the National Research Foundation of Korea (NRF) grant funded
by the Korea government [grant numbers RS-2025-00555316 and RS-2025-25415411].

\subsection*{Conflict of interest}
The author declares no conflict of interest.

\providecommand{\bysame}{\leavevmode\hbox to3em{\hrulefill}\thinspace}
\providecommand{\MR}{\relax\ifhmode\unskip\space\fi MR }
\providecommand{\MRhref}[2]{%
  \href{http://www.ams.org/mathscinet-getitem?mr=#1}{#2}
}
\providecommand{\href}[2]{#2}
\setlength{\bibsep}{3pt plus 0.5pt minus 0.5pt}

\end{document}